\documentclass[a4paper,12pt,reqno]{amsart}

\pdfoutput=1

\usepackage[margin=2.5cm, headsep=1cm, footskip=1cm]{geometry}
\usepackage[hang, flushmargin]{footmisc}
\usepackage[english]{isodate}
\usepackage{amsmath, amsthm, amssymb, mathtools}
\usepackage{enumitem}
\usepackage{xcolor}
\usepackage{tikz, tikzsymbols, tikz-cd}
\usepackage{float}
\restylefloat{figure}
 \usepackage[cmtip,all]{xy}
\usepackage{hyperref}
\usepackage{multicol}
\usepackage[capitalise, nameinlink, noabbrev, nosort]{cleveref}

\usetikzlibrary{decorations.markings,arrows.meta}

\tikzset{
    vertex/.style={circle, fill=black, inner sep=2.8pt},
    midarrow/.style={
        postaction={decorate},
        decoration={
            markings,
            mark=at position 0.52 with {\arrow{Stealth[length=6pt, width=4.5pt]}}
        }
    },
    c1/.style={blue, very thick, solid},
    c2/.style={red, very thick, dashed},
    c3/.style={teal, very thick, dotted},
    ckm2/.style={brown!75!black, very thick, dash pattern=on 2pt off 2.5pt},
    ckm1/.style={orange!90!yellow, very thick, dash pattern=on 7pt off 3.5pt on 1.5pt off 3.5pt},
    ck/.style={violet, very thick, dash pattern=on 9pt off 3pt}
}

\definecolor{indigo}{HTML}{492DA5}

\allowdisplaybreaks[2]
\setenumerate{listparindent=\parindent}

\providecommand{\noopsort}[1]{}

\makeatletter\g@addto@macro\bfseries{\boldmath}\makeatother

\makeatletter
\let\origsection\section
\renewcommand\section{\@ifstar{\starsection}{\nostarsection}}
\newcommand\sectionspace{\vspace{0.5ex}}
\newcommand\nostarsection[1]{\sectionspace\origsection{#1}\sectionspace}
\newcommand\starsection[1]{\sectionspace\origsection*{#1}\sectionspace}
\makeatother

\crefname{page}{page}{pages}

\setlist[enumerate]{font=\normalfont}
\crefname{enumi}{}{}
\crefname{enumii}{}{}

\numberwithin{equation}{section}
\crefname{equation}{equation}{equations}

\crefname{condition}{condition}{conditions}
\creflabelformat{condition}{#2(#1)#3}

\newtheorem{theorem}{Theorem}[section]

\crefname{thm}{Theorem}{Theorems}

\newtheorem{lemma}[theorem]{Lemma}
\crefname{lemma}{Lemma}{Lemmas}

\newtheorem{prop}[theorem]{Proposition}
\crefname{prop}{Proposition}{Propositions}

\newtheorem{cor}[theorem]{Corollary}
\crefname{cor}{Corollary}{Corollaries}

\theoremstyle{definition}

\newtheorem{definition}[theorem]{Definition}
\crefname{definition}{Definition}{Definitions}

\newtheorem{example}[theorem]{Example}
\crefname{example}{Example}{Examples}

\theoremstyle{remark}

\newtheorem{remark}[theorem]{Remark}
\crefname{remark}{Remark}{Remarks}

\crefname{remarks}{Remarks}{Remarks}

\newcommand{\vecspan}{\operatorname{span}}

\begin{document}

\title{Twisted Steinberg algebras:  Embeddings and Applications}

\author[L.O.~Clark]{Lisa Orloff Clark}
\address[L.O.~Clark]{School of Mathematics and Statistics, Victoria University of Wellington, PO Box 600, Wellington 6140, NEW ZEALAND}
\email{lisa.orloffclark@vuw.ac.nz}

\author[R.B. ~Dinoy]{Romar B. Dinoy}
\address[R.B.~Dinoy]{College of Teacher Education, Bohol Island State University-Clarin Campus, Poblacion Norte, Clarin, 6330, Bohol, PHILIPPINES}
\email{romar.dinoy@bisu.edu.ph}

\author[R.B. ~Muit]{Rizalyn B. Muit}
\address[R.B.~Muit]{College of Liberal Arts, Mathematics and Sciences, Jose Rizal Memorial State University-Dipolog Campus, Dipolog City, PHILIPPINES}
\email{rizalynmuit@jrmsu.edu.ph}

\author[N.D. ~Nam]{Nguyen Dinh Nam}
\address[N.D. ~Nam]{Faculty of Pedagogy, Ha Tinh University, Ha Tinh, Vietnam}
\email{nam.nguyendinh@htu.edu.vn}

\author[T.G. ~Nam]{Tran Giang Nam}
\address[T.G. ~Nam]{Institute of Mathematics, Vietnam Academy of Science and Technology, 18 Hoang Quoc Viet, Hanoi, Vietnam}
\email{tgnam@math.ac.vn}

\begin{abstract}
In this paper, we establish a universal property for twisted Steinberg algebras. We show that twisted Steinberg algebras can be embedded into direct products of matrix algebras over twisted Steinberg algebras of isotropy groups, and establish criteria for the embedding of matrix algebras into twisted Steinberg algebras. Moreover, we provide a complete characterization of Lie nilpotency and Lie solvability for twisted Steinberg algebras over commutative unital algebras over an arbitrary field. As consequences, we provide a complete characterization of Lie nilpotency and Lie solvability for Kumjian-Pask algebras and Leavitt labelled path algebras.

\bigskip	
\textbf{Mathematics Subject Classifications 2020}: 16S88, 16S99, 17B30, 05C25, 22A22\medskip

\textbf{Key words}: Twisted Steinberg algebra; Lie nilpotency and solvability; Kumjian-Pask algebra; Leavitt labelled path algebra.
\end{abstract}

\maketitle

\section{Introduction}

Steinberg algebras, introduced independently in \cite{Steinberg} and \cite{CaHF}, provide a purely algebraic analogue of groupoid $C^*$-algebras. Associated to an ample groupoid $G$ and a commutative unital ring $R$, the Steinberg algebra $A_R(G)$ serves as a unifying model for a wide variety of algebraic constructions, including Leavitt path algebras \cite{CS2015}, Kumjian-Pask algebras \cite{CFST2014}, inverse semigroup algebras \cite{Steinberg}, and partial crossed products \cite{BG2018}. Motivated by the role of twisted groupoid $C^*$-algebras in functional analysis, twisted Steinberg algebras $A_R(G, \Sigma)$ associated with a discrete twist $\Sigma$ over an ample Hausdorff groupoid $G$ were subsequently developed in \cite{ACCLMR} and \cite{ACCCLMRSS} to encompass an even broader class of algebras.

While some foundational aspects of twisted Steinberg algebras have been established, such as uniqueness theorems \cite{BCC}, graded structure \cite{naingue} and Cartan and semi-Cartan subalgebras \cite{ACCCLMRSS,BCLN}, several basic structural and representation-theoretic questions remain open. For example, untwisted Steinberg algebras admit a standard universal property in terms of representations of ample groupoids \cite[Theorem~3.3]{Rigby2021}, whereas a comparable universal property for twisted Steinberg algebras has yet to be established. Matrix embeddings are similarly undeveloped in the twisted setting; both embedding an algebra into direct products of matrix algebras and finding criteria for embedding full matrix algebras into it are classical ways to probe representation theory, polynomial identities, and finiteness conditions. Finally, determining when an associative algebra is Lie nilpotent or Lie solvable is a central problem in ring theory. Although complete characterizations are known for group algebras \cite{PASSI-PASSMAN-SEHGAL},  graph Leavitt path algebras \cite{Nam-Zhang} and ultragraph Leavitt path algebras \cite{Romar-Vilela-Nam}, the problem remains open for twisted Steinberg algebras.

We address these problems in this paper. First, we establish a universal property for twisted Steinberg algebras over a commutative unital ring, characterizing algebra homomorphisms from $A_R(\mathcal{G}; \Sigma)$ in terms of twist representations, see \cref{thm:up}. Our approach builds on many of the techniques developed for the untwisted case, adapting them to the twisted setting. 

We then apply this universal property to investigate matrix embeddings. In particular, we show that twisted Steinberg algebras embed into direct products of matrix algebras over twisted Steinberg algebras of isotropy groups. Furthermore, by applying the Amitsur–Levitzki theorem \cite[Theorem~1]{amitsur-levitzki}, we obtain necessary and sufficient conditions for an  $n \times n$ matrix algebra embeds into a twisted Steinberg algebra.  

Finally, by combining our embedding theorems with known results on matrix algebras and group algebras, we characterize Lie nilpotency and Lie solvability for twisted Steinberg algebras over commutative unital algebras over arbitrary fields. In particular, we show that large classes of twisted Steinberg algebras are neither Lie nilpotent nor Lie solvable. Applying these results, we obtain complete characterizations of Lie nilpotency and Lie solvability for twisted Kumjian-Pask algebras  and Leavitt labelled path algebras.

The paper is organized as follows. In \cref{sec:univ-pro}, we review ample Hausdorff groupoids, discrete twists, and twisted Steinberg algebras, culminating in the establishment of our universal property in \cref{thm:up}.
As a consequence, we show that every twisted Steinberg algebra is isomorphic to a quotient of the untwisted Steinberg algebra (Corollary \ref{cor:twistisquotient}). In \cref{sec:embed}, we investigate embeddings involving matrix algebras and present our main results in \cref{maintheo1} and \cref{maintheo3}. In \cref{sec:Lie-nil-sol-TSA}, we establish complete characterizations of Lie nilpotency and Lie solvability for twisted Steinberg algebras in Theorem \ref{thm:Lie-nil-TSA} and Theorems \ref{thm:Lie-sol-TSA1} and \ref{thm:Lie-sol-TSA2}, respectively. Finally, in \cref{sec:appl}, we apply these results to twisted Kumjian–Pask algebras (Theorem \ref{thm:nil-sol-KP}) and Leavitt labelled path algebras (Theorems \ref{thm:nil-LLPA} and \ref{thm:sol-LLPA}). We also provide an example of a Lie nilpotent and Lie solvable Leavitt labelled path algebra that does not belong to the class of ultragraph Leavitt path algebras (Example \ref{infinite-clock}).

\section{A universal property for twisted Steinberg algebras}\label{sec:univ-pro}

\subsection{Ample groupoids} A \textit{groupoid} $G$ is a small category in which every morphism is invertible. A detailed definition is found, for example, in \cite{Sims2020}.  We denote the \textit{composable pairs}  in a groupoid $G$ by $G^{(2)}\subseteq G \times G$, and the \textit{range} and \textit{source} maps by $r,s:G \to G$ where  $s(\alpha)=\alpha^{-1}\alpha$ and  $r(\alpha)=\alpha\alpha^{-1}$, for all $\alpha \in G$.  We write  $G^{(0)} := s(G) = r(G)$ for the \textit{unit space} of $G$. A \textit{topological groupoid} is a groupoid $G$ that is also a topological space and the topology is compatible with its structure, that is, inversion and composition are continuous maps. We say the groupoid is \textit{\'etale} if the source (or equivalently the range) map is a local homeomorphism. An open subset $U$ of $G$ is called an \textit{open bisection} if $s|_U$ and $r|_U$ are homeomorphisms onto open subsets of $G^{(0)}$. An \'etale groupoid $G$ is \textit{ample} if it has a basis of compact open bisections. In an ample groupoid, the collection of compact open bisections form an inverse semigroup.  

For all $x, y \in G^{(0)}$, we denote $G_x = r^{-1}(x)$, $G^x = s^{-1}(x)$, and $G^y_x = {G_x \cap G^y}$. The \textit{isotropy} of a groupoid $G$ is the set $$\mathrm{Iso}(G):= \{ \gamma \in G\mid r(\gamma)= s(\gamma)\} = \bigcup\limits_{x\in G^{(0)}} {G_x^x}.$$ 
The {\it orbit} of $x$ is the set
$$\mathcal{O}(x) := \{r(\alpha)\mid \alpha \in G_x\}.$$

\subsection{Discrete twists} Let $R^{\times}$ denote the group of multiplicative units in a commutative unital ring $R$, let $G$ be an ample Hausdorff groupoid,  and let $\Sigma$ be a topological groupoid.  We say $\Sigma$ is a \emph{discrete $R$-twist over $G$} (or just a \emph{discrete twist})  if there exists a sequence
		\[G^{(0)} \times R^{\times} \overset{i}{\rightarrow} \Sigma \overset{q}{\rightarrow} G\]
	where the groupoid $G^{(0)} \times R^{\times}$ is regarded as trivial group bundle with fibres $R^{\times}$, such that $i$ and $q$ are continuous groupoid homomorphisms that restrict to homeomorphisms of unit spaces. Furthermore the following conditions are satisfied:
    \begin{enumerate}
		\item[(DT1)]\label{DT1} The sequence is \textit{exact}, in the sense that $i(\{x\} \times R^{\times})=q^{-1}(x)$ for every $x\in G^{(0)}$, $i$ is injective, and $q$ is surjective.
		\item[(DT2)]\label{DT2} The groupoid $\Sigma$ is a \textit{locally trivial $G$-bundle}, in the sense that for each $\alpha \in G$, there is an open bisection $B_{\alpha}$ of $G$ containing $\alpha$, and a continuous map $P_{\alpha}: B_{\alpha} \to \Sigma$ such that 
		\begin{itemize}
			\item[(i)] $q \circ P_{\alpha} = \mathrm{id}_{B_{\alpha}}$;
			\item[(ii)] the map $(\beta, t) \mapsto i(r(\beta,t))P_{\alpha}(\beta)$ is a homeomorphism from $B_{\alpha}\times R^{\times}$ to $q^{-1}(B_{\alpha})$. 
		\end{itemize}   
		\item[(DT3)]\label{DT3} The image of $i$ is \textit{central} in $\Sigma$, in the sense that for all $\sigma \in \Sigma$ and $t \in R^{\times}$, $i(r(\sigma), t)\sigma = \sigma~i(s(\sigma), t)$ .  
	\end{enumerate}
    We will denote a discrete twist $\Sigma$ over $G$ by $\Sigma \hookrightarrow G$ and will identify $G^{(0)}$ and $\Sigma^{0}$. Note that  $\Sigma$ is automatically ample and Hausdorff by \cite[Lemma~4.3(d)]{ACCLMR} and \cite[Corollary~2.3]{ACCCLMRSS}.

Given a discrete twist $\Sigma \hookrightarrow G$, there is a continuous free action of $R^{\times}$ on $\Sigma$, see \cite[page 14]{ACCLMR}, given by 
\[t \cdot \sigma = i(r(\sigma),t)\sigma~\text{for all}~t \in R^{\times}~\text{and}~\sigma \in \Sigma.\] 
This action preserves the source and range of elements in $\Sigma$.  The properties of discrete twists ensure that the orbit of a unit $x$ is the same if you view it as the orbit in $\Sigma$ as if you view it as the orbit in $G$.  

A {\it $2$-cocycle} is a continuous function $\sigma: G^{(2)} \longrightarrow R^{\times}$ that satisfies the {\it $2$-
cocycle identity}:
$$\sigma(\alpha, \beta) \sigma(\alpha\beta, \gamma) = \sigma(\alpha, \beta\gamma) \sigma(\beta, \gamma),$$
for all $\alpha, \beta, \gamma\in G^{(3)}$, and is {\it  normalised}, in the sense that \[\sigma(r(\gamma), \gamma) = 1 = \sigma(\gamma, s(\gamma)),\] for all $\gamma\in G$.

Let $G$ be an ample Hausdorff groupoid and $\sigma: G^{(2)} \longrightarrow R^{\times}$ a continuous $2$-cocycle. Let $G \times_{\sigma} R^{\times}$ be the set $G\times R^{\times}$
endowed with the product topology, with multiplication given by
\[(\alpha, k)(\beta, t) := (\alpha\beta, \sigma(\alpha, \beta) kt),\] and inversion given by
\[(\alpha, k)^{-1}:= (\alpha^{-1}, \sigma(\alpha, \alpha^{-1})^{-1}k^{-1})= (\alpha^{-1}, \sigma(\alpha^{-1}, \alpha)^{-1}k^{-1})\]
for all $\alpha, \beta\in G^{(2)}$ and $k, t\in R^{\times}$. Then 
$G \times_{\sigma} R^{\times}$ is an ample Hausdorff groupoid. Define $i: G^{(0)} \times_{\sigma} R^{\times}\longrightarrow G \times_{\sigma} R^{\times}$ by $i(x, k) = (x, k)$ and $q: G \times_{\sigma} R^{\times} \longrightarrow G$ by $q(\alpha, k) = \alpha$. We have that $(G \times_{\sigma} R^{\times}, i, q)$  is a discrete twist over $G$; see \cite[Example~4.5]{ACCLMR}.

\subsection{Twisted Steinberg algebras}  Given a topological space $X$ and a ring $R$, the $R$-module of locally constant functions from $X$ to $R$ is written as $C(X,R)$.  If we view $R$ as a discrete topological space,  locally constant functions are continuous.  
If $\Sigma \hookrightarrow G$ is a discrete twist, we say $f \in C(\Sigma, R)$ is \emph{$R^\times$-contravariant} if 
\[
f(t \cdot x)=t^{-1}f(x) \quad \text{for every} \quad t \in R^{\times} \text{ and } x \in \Sigma.\]  

The {\it twisted Steinberg algebra} of a discrete twist $\Sigma \hookrightarrow G$ is the set 
\[A_R(G;\Sigma) := \{ f \in C(\Sigma,R)\mid f~\text{is}~ R^\times\text{-}~\text{contravariant and}~q(\text{supp}(f))~\text{is compact}\}.\]
Convolution is defined using a section $S:G \to \Sigma$, not necessarily continuous,  and is independent of the choice of section.  More precisely, if $S$ is a section, $f,g \in A_R(G;\Sigma)$ and $\sigma \in \Sigma$, convolution is given by
    $$(f * g)(\sigma) := \sum\limits_{\alpha\in G^{r(\sigma)}\cap \text{supp}_G(f)} f(S(\alpha))g(S(\alpha)^{-1}\sigma).$$
    
Similar to the untwisted Steinberg algebra, the twisted Steinberg algebra is determined by certain functions on compact open bisections.  For a compact open bisection $B \subseteq \Sigma$, define $\tilde{1}_B:\Sigma \to R$ such that for $\sigma \in \Sigma$ 
\[
\tilde{1}_{B}(\sigma) = 
\begin{cases}
t^{-1} & \text{if}~\sigma \in t\cdot B,~\text{for some}~t \in R^\times,\\
0 & \text{otherwise}.
\end{cases}
\]
Then $\tilde{1}_{B}*\tilde{1}_{D}=\tilde{1}_{BD}$
for compact open bisections $B$ and $D$ in $\Sigma$ and these functions generate the algebra: by \cite[Proposition~2.8]{ACCCLMRSS},
\[A_R(G;\Sigma) = \vecspan \{\tilde{1}_{B} \mid B \text{ is a compact open bisection of } \Sigma\}.\]
Furthermore, every element $f$ of $A_R(G;\Sigma)$ can be expressed as $\sum_{B \in F}r_B\tilde{1}_B$ such that the collection 
$\{q(B)\mid B \in F\}$ is a mutually disjoint collection in $G$ and each $r_B \in R$. 

Note that if $G$ is an ample Hausdorff groupoid and $\sigma:G^{(2)} \to R^{\times}$ is a continuous $2$-cocycle, then the twisted $R$-algebra $A_R(G;\sigma):= A_R(G; G \times_{\sigma} R^{\times})$ is an example (and hence is isomorphic to) one of our more general twisted Steinberg algebras; see \cite[Theorem~4.23]{ACCLMR}.
We also recover the untwisted Steinberg algebra $A_R(G)$  using the trivial cocycle $\sigma(\alpha, \beta)=1$ for all $(\alpha,\beta) \in G^{(2)}$.

Let $G$ be a discrete group (and hence $G$ is an ample Hausdorff groupoid), and $\sigma: G^2 \longrightarrow R^{\times}$ a continuous $2$-cocycle. Then $A_R(G, \sigma)$ is exactly the twisted group $R$-algebra:
$$R^{\sigma}[G] = \{\sum_{g\in G}r_g\delta_g\mid g\in G\},$$ where $$(r_g\delta_g) (r_h\delta_h) = \sigma(g, h)r_gr_h\delta_{gh}$$ for all $g, h\in G$.

\subsection{Universal property}  We present a universal property for twisted Steinberg algebras that generalises the untwisted version of \cite[Theorem~3.3]{Rigby2021} (which improves upon \cite[Theorem~3.10]{CFST2014}).
Let $\Sigma \hookrightarrow G$ be a discrete $R$-twist and let $N$ be a semigroup of compact open bisections in $\Sigma$. Let $Q$ be an $R$-algebra. A \emph{twist representation} of $N$ in $Q$ is a family 
$\{t_B \mid B \in N\}$
satisfying the following relations:
\begin{enumerate}
\item[(R1)]\label{r1} $t_{\emptyset} = 0$ if $\emptyset \in N$;
\item[(R2)]\label{r2}  $t_Bt_D = t_{BD}$ for all $B,D \in N$; 
\item[(R3)]\label{r3} $\sum_{B\in F} t_B = t_{\cup F}$ for all finite $F \subseteq N$ such that $\cup F \in N$ and $B \cap D = \emptyset$ for distinct $B,D \in F$; 
\item[(R4)]\label{r4} $t_{z \cdot B} = z \, t_B$ for all $B \in N$ and  $z \in R^\times$.
\end{enumerate}

We show the twisted Steinberg algebra is universal for twist representations of certain semigroups $N$ of compact open bisections. 
\begin{theorem}[Universal Property for Twisted Steinberg Algebras]\label{thm:up}
Let $\Sigma \hookrightarrow G$ be a discrete twist.  Suppose $N$ is a semigroup of compact open bisections in $\Sigma$ and is a basis for the topology on $\Sigma$. In addition, suppose $N$ satisfies the following properties: 
    \begin{enumerate}
    \item \label{Nup1} $\emptyset \in N$ and $N$ is closed under finite intersections;
    \item \label{Nup2} for all $B,C \in N$, the relative complement $B\setminus C$ is a finite union of disjoint sets in $N$.
    \end{enumerate}
   Then $\{\tilde{1}_B \mid B \in N\}$ is a twist representation of $N$ in $A_R(G;\Sigma)$, and it generates $A_R(G;\Sigma)$ as an $R$-module. Moreover, every $R$-algebra $Q$ containing a twist representation $\{t_B \mid B \in N\}$ of $N$,  admits a unique $R$-algebra homomorphism 
   \[
   \pi:A_R(G;\Sigma) \to Q \quad \text{such that} \quad \pi(\tilde{1}_B) = t_B.
   \]
\end{theorem}

\begin{remark}
    If $N$ is the set of all compact open bisections, then it certainly satisfies conditions \eqref{Nup1} and \eqref{Nup2} of Theorem~\ref{thm:up}.  The point is that not all bisections are needed.  
\end{remark}

\begin{proof}
That $\{\tilde{1}_B \mid B \in N\}$ is a twist representation of $N$ is straightforward to check.  To see that it generates all of $A_R(G;\Sigma)$ as an $R$-module, it suffices to show that $\tilde{1}_B$ is in the span for any compact open bisection $B \subseteq \Sigma$.
This follows from the untwisted argument in the proof of \cite[Theorem~3.3]{Rigby2021}. 

Now, let $Q$ be an $R$-algebra that contains a twist representation of $N$. Define a map
\[\pi:A_R(G;\Sigma) \to Q \quad \text{such that} \quad \pi(\sum_{B \in F}r_B\tilde{1}_B) = \sum_{B \in F}r_Bt_B
\]
where $F$ is a finite collection of compact open bisections such that $\{q(B) \mid B \in F\}$ is a mutually disjoint collection in $G$ and each $r_B \in R\setminus \{0\}$. We show that $\pi$ is a well-defined algebra homomorphism. 

The key to showing well-defined is to show $\pi(f)$ does not depend on how an element in $A_R(G;\Sigma)$ is expressed.  We can again appeal to the proof of \cite[Theorem~3.3]{Rigby2021}. 
Finally, we verify $\pi$ is an algebra homomorphism, but this is clear from property (R2).
\end{proof}

With this, we obtain the following result, which shows that every twisted Steinberg algebra is isomorphic to a quotient of an untwisted Steinberg algebra.  This is the algebraic analogue of a corresponding result for groupoid $C^*$-algebras appearing, for example, in \cite{CDGaHV} and goes back to the work of Renault \cite{Renault1987}.  

\begin{cor}\label{cor:twistisquotient}
The twisted Steinberg algebra $A_R(G; \Sigma)$ is isomorphic to the $R$-algebra $A_R(\Sigma)/I$, where $I$ is the ideal of $A_R(\Sigma)$ generated by the set $\{\tilde{1}_{t\cdot B} - t\tilde{1}_B \mid B \text{ is a compact open bisection in } \Sigma, t\in R^{\times}\}$.
\end{cor}

\begin{proof}
   For any $B \subseteq \Sigma$, let $1_B:\Sigma \to R$ denote the characteristic function on $B$. Since elements of the form $1_B +I$, where $B$ is a compact open bisection, form a twist representation,
   Theorem~\ref{thm:up} gives us a homomorphism from $A_R(G;\Sigma)$ to $A_R(\Sigma)/I$.  Clearly, this homomorphism is surjective.

   To see that the map is injective, it suffices to show that there is a well-defined inverse homomorphism.  Using the universal property of $A_R(\Sigma)$ as stated in \cite[Theorem~3.10]{CFST2014}, there is a homomorphism from $A_R(\Sigma)$ to $A_R(G;\Sigma)$ that takes $1_B$ to $\tilde{1}_B$ for each compact open bisection $B$ in $\Sigma$.  Note that this homomorphism vanishes on $I$ and therefore induces a well-defined homomorphism on the quotient. This is the inverse map we are after.
\end{proof}

\subsection{Twisted group algebras inside twisted Steinberg algebras}  
Let $\Sigma \hookrightarrow G$ be a discrete twist and $u\in \Sigma^{(0)}= G^{(0)}$. We then immediately have the following discrete twist:
\[\{u\} \times R^{\times} \overset{i}{\rightarrow} \Sigma^u_u \overset{q}{\rightarrow} G^u_u.\]  Note that condition (DT2), for example,  is trivial in this setting because the subspace topology on both $G$ and $\Sigma$ are discrete. 
Moreover, by applying Corollary~\ref{cor:twistisquotient}, we obtain the following useful corollary.

\begin{cor}\label{cor:iso-gro-alg}
The twisted Steinberg algebra $A_R(G^u_u; \Sigma^u_u)$ is isomorphic to the $R$-algebra $R[\Sigma^u_u]/I_u$, where $I_u$ is the ideal of $R[\Sigma^u_u]$ generated by the set $\{\delta_{t\cdot g} - t\delta_g\mid g\in \Sigma^u_u, t\in R^{\times}\}$.
\end{cor}


\section{Embeddings}\label{sec:embed}
In this section, building on the results of Section \ref{sec:univ-pro}, we show that twisted Steinberg algebras can be embedded into direct products of matrix algebras over twisted Steinberg algebras of isotropy groups. We also establish criteria for the embedding of matrix algebras into twisted Steinberg algebras.

\subsection{Twisted Steinberg algebras embed into direct products of matrices}
Most of this section establishes the machinery we use to prove Theorem~\ref{maintheo1} below.  The theorem says that we can embed any twisted Steinberg algebra into a direct product of matrix algebras over twisted Steinberg algebras of isotropy groups.

Let $\Sigma \hookrightarrow G$ be a discrete twist and $u\in \Sigma^{(0)}= G^{(0)}$. We write
\begin{center}
$G_u = \{\alpha\in G\mid s(\alpha) = u\}$\quad and we can identify \quad $\Sigma_u = q^{-1}(G_u)$.
\end{center}

We denote by $V_u$ the set of all finitely supported functions $\xi: \Sigma_u \longrightarrow R$ satisfying 
$$\xi(t\cdot \alpha) = t^{-1}\xi(\alpha)$$ for all $\alpha\in \Sigma_u$ and $t\in R^{\times}$. It is obvious that $V_u$ is an $R$-module. Let $R[\Sigma_u]$ be the free $R$-module with base $\{e_{\alpha}\mid \alpha \in \Sigma_u\}$ and  $J_u$ the submodule generated  by the set $\{e_{t\cdot \alpha} - te_{\alpha}\mid \alpha \in \Sigma_u, t\in R^{\times}\}$. We then have 
$$V_u \cong R[\Sigma_u]/J_u$$ as $R$-modules. For each $g\in \Sigma^u_u$, we define a map $\rho_g: V_u \longrightarrow V_u$ by setting:  $$\rho_g(e_{\alpha} + J_u) = e_{\alpha g} + J_u$$ for each $\alpha\in \Sigma_u$. We claim that $\rho_g$ is well defined. Indeed, we have 
$$\rho_g(e_{t\cdot \alpha} + J_u) = e_{(t\cdot \alpha)g} +J_u = e_{t\cdot (\alpha g)} +J_u = te_{\alpha g} +J_u = t\rho_g(e_{\alpha} + J_u)$$ for all $\alpha\in \Sigma_u$ and $t\in R^{\times}$, showing the claim. It is straightforward to check that $\rho_g$ is an endomorphism of the $R$-module $V_u$.

\begin{lemma}\label{lem3.1}
The map $\rho: A_R(G^u_u; \Sigma^u_u)\longrightarrow \textnormal{End}_R(V_u)^{op}$, determined by $\delta_g \longmapsto \rho_g$ for all $g\in \Sigma^u_u$, is an $R$-algebra homomorphism.  
\end{lemma}
\begin{proof}
Let $1_{V_u}$ denote the identity in $\textnormal{End}_R(V_u)^{op}$ and recall that multiplication in the opposite algebra is defined such that $fg = g \circ f$. By Corollary \ref{cor:iso-gro-alg}, it suffices to show that 
$$\rho(\delta_{gh}) = \rho(\delta_g) \rho(\delta_h),\quad  \rho(\delta_{t\cdot g}) =  t\rho(\delta_{g}),\quad \text{ and }\quad \rho(\delta_u) = 1_{V_u}$$ for all $g, h\in \Sigma^u_u$ and $t\in R^{\times}$. Indeed, we have 
\begin{align*}\rho(\delta_{gh})(e_{\alpha} + J_u) &= e_{\alpha(gh)} +J_u= (\rho(\delta_g) \rho(\delta_h))(e_{\alpha} + J_u),\\ 
\rho(\delta_{t\cdot g})(e_{\alpha} + J_u) &= e_{\alpha (t\cdot g)} + J_u=e_{t\cdot (\alpha g)} + J_u = te_{\alpha g} + J_u = (t\rho(\delta_g))(e_{\alpha} + J_u), \text{ and }\\
\rho(\delta_u)(e_{\alpha} + J_u) &= e_{\alpha u} + J_u = e_{\alpha} + J_u
\end{align*}
for all $\alpha \in \Sigma_u$, finishing the proof.
\end{proof}

Lemma \ref{lem3.1} shows that $V_u$ is a right $A_R(G^u_u; \Sigma^u_u)$-module under the action defined by:
$$\xi\cdot \beta = (\rho(\beta))(\xi)$$ for all $\xi \in V_u$ and $\beta \in A_R(G^u_u, \Sigma^u_u)$. In particular, $(e_{\alpha} +J_u)\cdot (\delta_{g} + I_u) = e_{\alpha g} +J_u$ for all $\alpha \in \Sigma_u$ and $g\in \Sigma^u_u$.
Define a relation $\equiv_u$ on $G_u$ as follows: for all $\alpha, \beta\in G_u$, 
$$\alpha \equiv_u \beta \quad \Longleftrightarrow\quad \alpha G^u_u = \beta G^u_u.$$ 
Then $\equiv_u$ is an equivalence relation.  We denote by $G_u/G^u_u$ the equivalence classes in
$G_u$  with respect to this equivalence relation. We then have 
$$G_u = \bigsqcup_{\alpha\in T}\alpha G^u_u,$$ where $T\subseteq G_u$ is a fixed set of representatives for each of the classes in $G_u/G^u_u$. For each $\alpha \in T$, we choose a fixed element $\tilde{\alpha} \in q^{-1}(\alpha)\subset \Sigma_u$. Put 
$$\tilde{T}:= \{\tilde{\alpha}\mid \alpha \in T\} \subset \Sigma_u.$$ We claim that $$\mu: \tilde{T}\times \Sigma^u_u\longrightarrow \Sigma_u, \quad (\tilde{\alpha}, g)\longmapsto \tilde{\alpha}g,$$ is a bijective. 
To prove the claim, assume that $\tilde{\alpha_1}g_1 = \tilde{\alpha_2}g_2$, where $\tilde{\alpha_1}\in \tilde{T}$ and  $g_1 \in \Sigma^u_u$. It follows that $\alpha_1 q(g_1) = \alpha_2 q(g_2)$ in $G_u$, that is, $\alpha_1 \equiv \alpha_2$, and so $\tilde{\alpha_1} = \tilde{\alpha_2}$. Therefore, we have $g_1 = (\tilde{\alpha_1})^{-1} \tilde{\alpha_1} g_1 = (\tilde{\alpha_2})^{-1} \tilde{\alpha_2} g_2 = g_2$. Therefore, $\mu$ is injective.

Next let $\beta$ be an element of $\Sigma_u$. We then have $q(\beta)\in G_u$ and hence, there is a unique a pair $(\alpha, g) \in G_u\times G^u_u$ such that $q(\beta) = \alpha g$. Take $\tilde{g} \in q^{-1}(g)\subset G^u_u$. Since $q(\tilde{\alpha}\tilde{g}) = \alpha g = q(\beta)$, there is a unique element $t\in R^{\times}$ such that $$\beta = t\cdot (\tilde{\alpha}\tilde{g}) = \tilde{\alpha}(t\cdot\tilde{g}),$$ showing that $\mu$ is surjective, proving the claim.

\begin{prop}\label{prop3.2} The set
$V_u$ is a free right $A_R(G^u_u; \Sigma^u_u)$-module with base 
\[ \{e_{\tilde{\alpha}} + J_u\mid \alpha\in T\}.\]
\end{prop}
\begin{proof}
Since $\{e_{\beta} \mid \beta \in \Sigma_u\}$ is a base for $R[\Sigma_u]$,  the $A_R(G_u^u; \Sigma^u_u)$-module $V_u$ is generated by $\{e_{\beta} + J_u\mid \beta \in \Sigma_u\}$. Moreover, for each $\beta\in \Sigma_u$, since $\mu$ is a bijective, there is a unique pair $(\alpha, g)\in T\times \Sigma^u_u$ such that $\beta = \tilde{\alpha} g$. It follows that 
$$e_{\beta} + J_u = e_{\tilde{\alpha} g} + J_u = (e_{\tilde{\alpha}} + J_u)\cdot (\delta_g + I_u).$$
Therefore, the $A_R(G_u^u; \Sigma^u_u)$-module $V_u$ is generated by $ \{e_{\tilde{\alpha}} + J_u\mid \alpha\in T\}$.

We show these generators are linearly independent. Suppose that $\sum_{\alpha\in T} (e_{\tilde{\alpha}} + J_u)\cdot b_{\alpha} = 0$, where $b_{\alpha} \in A_R(G_u^u; \Sigma^u_u)$. Write $$b_{\alpha} = \sum_{g\in \Sigma^u_u}r_{\alpha, g}\delta_g + I_u,$$ where each $r_{\alpha, g} \in R$. We then have 
$$\sum_{\alpha\in T}\sum_{g\in \Sigma^u_u}r_{\alpha, g}e_{\tilde{\alpha} g} + J_u = \sum_{\alpha\in T} (e_{\tilde{\alpha}} + J_u)\cdot b_{\alpha} = 0$$ in
$V_u = R[\Sigma_u]/J_u$. Equivalently, $\sum_{\alpha\in T}\sum_{g\in \Sigma^u_u}r_{\alpha, g}e_{\tilde{\alpha} g}\in J_u$.

Since $\Sigma_u = \bigsqcup_{\alpha\in T}\tilde{\alpha}
\Sigma^u_u,$ it follows that $R[\Sigma_u] = \bigoplus_{\alpha\in T}R[\tilde{\alpha}\Sigma^u_u]$. We also have $$e_{t \cdot (\tilde{\alpha} g)} - t e_{\tilde{\alpha} g} = e_{\tilde{\alpha}(t \cdot g)} - t e_{\tilde{\alpha} g}\in J_u \cap R[\tilde{\alpha}\Sigma^u_u]$$ for all $t\in R^{\times}$, $\alpha\in T$ and $g\in \Sigma^u_u$. Therefore, $J_u = \bigoplus_{\alpha\in T} (J_u \cap R[\tilde{\alpha}\Sigma^u_u])$. This implies that 
$$\sum_{g\in \Sigma^u_u}r_{\alpha, g}e_{\tilde{\alpha} g} \in J_u \cap R[\tilde{\alpha}\Sigma^u_u]$$ for all $\alpha \in T$. Since the map $\Sigma^u_u \longrightarrow \tilde{\alpha}\Sigma^u_u$, $g\longmapsto \tilde{\alpha}g$, is a bijective, we obtain that an $R$-module isomorphism $\nu: R[\Sigma^u_u] \longrightarrow R[\tilde{\alpha}\Sigma^u_u]$ defined by $\delta_g \longmapsto e_{\tilde{\alpha}g}$. It is obvious that $\nu(I_u) = J_u$. It follows that $\sum_{g\in \Sigma^u_u}r_{\alpha, g}\delta_g  = \nu^{-1}(\sum_{g\in \Sigma^u_u}r_{\alpha, g}e_{\tilde{\alpha} g} )\in I_u$, and so $b_{\alpha}= \sum_{g\in \Sigma^u_u}r_{\alpha, g}\delta_g + I_u =0$ in $A_R(G^u_u; \Sigma^u_u)$, thus finishing the proof.
\end{proof}

We next define a left $A_R(G;\Sigma)$-module structure on $V_u$. For each a compact open bisection $B$ of $\Sigma$, we define a map $t_B: V_u\longrightarrow V_u$ as follows:
$$t_B(e_{\alpha} + J_u) = \begin{cases}
e_{\beta\alpha} + J_u & \text{if there exists }  \beta \in  B~\text{such that}~ s(\beta) = r(\alpha),\\
0 & \text{otherwise}\end{cases}$$ for all $\alpha\in \Sigma_u$.

\begin{lemma}\label{lem3.3}For each compact open bisection $B$ in $\Sigma$, the map
$t_B$ is an endomorphism of the right $A_R(G^u_u; \Sigma^u_u)$-module $V_u$.
\end{lemma}
\begin{proof}
By Proposition \ref{prop3.2}, $V_u$ is a free right $A_R(G^u_u; \Sigma^u_u)$-module with base $ \{e_{\tilde{\alpha}} + J_u\mid \alpha\in T\}$. Thus it immediately follows that $t_B$ is an endomorphism of the right $A_R(G^u_u; \Sigma^u_u)$-module $V_u$.
\end{proof}

Lemma \ref{lem3.3} provides us with the following useful result.

\begin{prop}\label{prop3.4}
Let $\Sigma \hookrightarrow G$ be a discrete twist and fix $u \in G^{(0)}$.  The map $\pi_u: A_R(G; \Sigma)\longrightarrow \textnormal{End}_{A_R(G^u_u; \Sigma^u_u)}(V_u)$, defined by $\tilde{1}_B \longmapsto t_B$ for every compact open bisection $B$ of $\Sigma$, is an $R$-algebra homomorphism. If, in addition, $|\mathcal{O}(u)| < \infty$, then $\pi_u$ is surjective.
\end{prop}
\begin{proof}
To prove the Proposition, we aim to apply the universal property for twisted Steinberg algebras, Theorem~\ref{thm:up}.
By Lemma \ref{lem3.3}, each $t_B \in \textnormal{End}_{A_R(G^u_u; \Sigma^u_u)}(V_u)$.   Let $B$ and $D$ be  compact open bisections in $\Sigma$ and let $\alpha\in \Sigma_u$. 
If there exist elements $\beta\in B$ and $\gamma \in D$ such that $s(\beta) = r(\gamma)$ and $s(\gamma) = r(\alpha)$, then $$t_Bt_D(e_{\alpha} + J_u) = e_{\beta\gamma\alpha} + J_u = t_{BD}(e_{\alpha} + J_u).$$
Otherwise, we have $$t_{B}t_D(e_{\alpha} + J_u) = 0 = t_{BD}(e_{\alpha} + J_u),$$ and so $t_Bt_D = t_{BD}$.
Thus condition (R2) in the definition of a twist representation holds, and it is straightforward to check that condition (R1) and (R3) holds as well.

For condition (R4), let $B$ be a compact open bisection in $\Sigma$, let $z\in R^{\times}$ and let $\alpha\in \Sigma_u$. If there exists an element $\beta\in B$ such that $s(\beta) =  r(\alpha)$, then we have 
$$zt_B(e_{\alpha} + J_u) = ze_{\beta\alpha} + J_u = e_{z\cdot(\beta\alpha)} + J_ue_{(z\cdot\beta)\alpha} + J_u= t_{z\cdot B}(e_{\alpha} + J_u).$$ Otherwise, we have $zt_B(e_{\alpha} + J_u) =0 = t_{z\cdot B}(e_{\alpha} + J_u),$ and so $t_{z\cdot B} = zt_B$.

From these observations, we see that 
\[\{t_B \mid B \text{ is a compact open bisection in $\Sigma$}\}\]
is a twist representation of the set of all compact open bisections in $\textnormal{End}_{A_R(G^u_u; \Sigma^u_u)}(V_u)$.  Thus by Theorem \ref{thm:up}, there exists an $R$-algebra homomorphism 
\[\pi_u: A_R(G; \Sigma)\longrightarrow \textnormal{End}_{A_R(G^u_u; \Sigma^u_u)}(V_u) \quad \text{such that} \quad \pi_u(\tilde{1}_B) = t_B\] for every compact open bisection $B$ of $\Sigma$.

Now assume that $|\mathcal{O}(u)| =n$. Choose $u_1, u_2, \hdots,u_n \in \mathcal{O}(u)$ with $u_1=u$ and $u_i \not = u_j$ for all $1\le i \not=j\le n$. Since $G^{(0)}$ is Hausdorff, there exist compact open subsets $U_1, \ldots, U_n$ of $G^{(0)}$ such that $u_i\in U_i$ for all $i$, and $U_i\cap U_j = \emptyset$ for all $1\le i \neq j\le n$. By Proposition \ref{prop3.2}, choose $\alpha_1, \ldots, \alpha_u\in \Sigma$ such that $r(\alpha_i) = u_i$ and $s(\alpha_i) =u$ for all $1\le i\le n$, and such that $\{e_{\alpha_i} + J_u\mid 1\le i\le n\}$ is a base for the free right $A_R(G^u_u; \Sigma^u_u)$-module $V_u$.

For each $1\le i, j\le n$ and $x\in A_R(G^u_u; \Sigma^u_u)$, define $E_{i,j, x} \in \text{End}_{A_R(G^u_u; \Sigma^u_u)}(V_u)$  as follows:
$$E_{i,j, x}(e_{\alpha_k} + J_u) = \begin{cases}
(e_{\alpha_j} + J_u)\cdot x & \text{if }  k = i,\\
0 & \text{otherwise}.\end{cases}$$
Since $V_u$ is a free right $A_R(G^u_u; \Sigma^u_u)$-module with  basis $\{e_{\alpha_i} + J_u\mid 1\le i\le n\}$, every $f\in \text{End}_{A_R(G^u_u; \Sigma^u_u)}(V_u)$ can be expressed in the form: $$f = \sum^{n}_{i, j=1} E_{i, j, x_{ij}},$$ where $x_{ij}\in A_R(G^u_u; \Sigma^u_u)$. 
We now claim that $\pi_u$ is surjective. It suffices to show that $E_{i,j, x} \in \text{Im}(\pi_u)$ for all $1\le i, j\le n$ and $x\in A_R(G^u_u; \Sigma^u_u)$. 
Indeed, by \cite[Corollary~2.3]{ACCCLMRSS}, $\Sigma$ is ample.
Hence, there exist compact open bisections $V_1,V_2, \hdots, V_n$ in $\Sigma$ containing $\gamma_1, \gamma_2, \hdots, \gamma_n$, respectively. By multiplying each of the bisections on the left by $U_i$ (and relabeling), without loss of generality, we can  assume that $r(V_i) \cap r(V_j) = \varnothing$ for all $1\le i \not=j\le n$. We express $$x = \sum^{m}_{k=1}r_k\delta_{g_k} + I_u\in A_R(G^u_u; \Sigma^u_u),$$ where $r_k\in R$ and $g_k\in \Sigma^u_u$. Since $\Sigma$ is ample, there exist compact open bisections $B_1, \hdots, B_m$ in $\Sigma$ containing $g_1, \hdots, g_m$, respectively. We then have that $D_k:= V_jB_kV^{-1}_i$ is a compact open bisection in $\Sigma$ containing $\alpha_jg_k\alpha^{-1}_i$ for every $1\le k\le m$, and $$r_k t_{D_k}(e_{\alpha_i} + J_u)= r_ke_{(\alpha_jg_k\alpha^{-1}_i)\alpha_i} + J_u = r_ke_{\alpha_jg_k} + J_u,$$ and $$r_k t_{D_k}(e_{\alpha_l} + J_u)= 0$$ for all $l\neq i$ and $1\le k\le m$ (since $r(V_i)\cap r(V_l)= \emptyset$). This implies that
$$\sum^m_{k=1}r_kt_{D_k}(e_{\alpha_i} + J_u)= \sum^m_{k=1}r_ke_{\alpha_jg_k} + J_u= (e_{\alpha_j}+J_u)\cdot x = E_{i,j, x}(e_{\alpha_i} + J_u),$$ and $$\sum^m_{k=1}r_kt_{D_k}(e_{\alpha_l} + J_u)= 0$$ for all $l\neq i$, and so $\sum^m_{k=1}r_kt_{D_k} = E_{i,j, x}$, showing the claim, thus finishing the proof.

\end{proof}

\begin{remark}\label{rem3.5} Notice that $\text{End}_{A_R(G^u_u; \Sigma^u_u)}(V_u)\subset \text{End}_R(V_u)$ and by Proposition \ref{prop3.4},
$V_u$ is a left $A_R(G;\Sigma)$-module under the action defined by  $$\tilde{1}_B\cdot (e_{\alpha} + J_u) = \begin{cases}
e_{\beta\alpha} + J_u & \text{if there exists }  \beta \in  B~\text{such that}~ s(\beta) = r(\alpha),\\
0 & \text{otherwise}\end{cases}$$ for all compact open bisections $B$ of $\Sigma$ and $\alpha\in \Sigma_u$. This gives a functor:  
$$\text{Ind}_u: A_R(G^u_u; \Sigma^u_u)-\text{Mod} \longrightarrow  A_R(G; \Sigma)-\text{Mod} \quad \text{such that} \quad M\longmapsto V_u\otimes_{A_R(G^u_u; \Sigma^u_u)} M.$$

We note that Steinberg introduced this functor in the setting of untwisted Steinberg algebras of (not necessarily Hausdorff) ample groupoids in \cite[Section 7]{Steinberg}. In this setting, $A_R(G^u_u; \Sigma^u_u)$ is replaced with the group algebra $A_R(G^u_u) \cong R[G^u_u]$. 
\end{remark}

We can now state the first main result of this section.
\begin{theorem}\label{maintheo1}
Let $\Sigma \hookrightarrow G$ be a discrete twist. Then there exists an injective $R$-algebra homomorphism
$$A_R(G; \Sigma)\longrightarrow \prod_{u\in \Sigma^{(0)}}M_{\mathcal{O}(u)}(A_R(G^u_u; \Sigma^u_u)).$$
\end{theorem}
\begin{proof}
By Proposition \ref{prop3.4}, there exists an  $R$-algebra homomorphism
$$\pi: A_R(G; \Sigma)\longrightarrow \prod_{u\in \Sigma^{(0)}}\textnormal{End}_{A_R(G^u_u; \Sigma^u_u)}(V_u)$$ such that $\pi(f) = (\pi_u(f))_{u\in \Sigma^{(0)}}$ for all $f\in A_R(G;\Sigma)$. 
Let $f$ be an element of $A_R(G;\Sigma)$ such that $\pi(f) =0$; that is, $\pi_u(f) =0$ for all $u\in \Sigma^{(0)}$. 
Fix $\sigma \in \Sigma$ with $u = s(\sigma)$. We then have $\sigma \in \Sigma_u$. Write $f = \sum_{i=1}^n c_i \tilde{1}_{B_i}$, where $c_i \in R$ and each $B_i \subseteq \Sigma$ is a compact open bisection in $\Sigma$. Then
$$0=\pi_{u}(f)(e_u + J_u)=\sum _{i:\,u\in s(B_{i})}c_{i}e_{\beta _i} + J_u\quad \text{in }V_{u},$$ where \(\beta_i \in B_i\) is the unique element satisfying \(s(\beta_i) = u\).

For each  \(\alpha \in G_u\), we fix an element \(\tilde{\alpha} \in q^{-1}(\alpha) \subset \Sigma_u\).
Then, the set
\[\mathcal{B}_{R}:=\{e_{\tilde{\alpha}} + J_u\mid \alpha \in G_u\}\]
is a free basis for the $R$-module $V_u$ (since every element \(\beta \in \Sigma_u\) with \(q(\beta) = \alpha \in G_u\) can be uniquely written in the form \(\beta = t \cdot \tilde{\alpha}\) for some \(t \in R^\times\), which implies \(e_{\beta} + J_u = te_{\tilde{\alpha}} + J_u\)).

We now express each $e_{\beta_i} + J_u$ in terms of the basis
$\mathcal{B}_R$
of $V_u$. 
For each $i$, let $\alpha_i:=q(\beta_i)\in G_u$. Since
$\beta_i$ and $\tilde{\alpha}_i$ belong to the same fiber of $q$,
there exists a unique $t_i\in R^\times$ such that
\[
\beta_i=t_i\cdot\tilde{\alpha}_i.
\]
Consequently,
\[
e_{\beta_i} + J_u=t_ie_{\tilde{\alpha}_i} + J_u.
\]
Substituting this expression into the preceding equation, we obtain that
\[
0=\sum _{i:\,u\in s(B_{i})}c_{i}e_{\beta _i} + J_u=\sum_{i:\,u\in s(B_i)}c_it_ie_{\tilde{\alpha}_i} + J_u.
\]
Grouping the terms according to the values of $\tilde{\alpha}$, and using the linear independence of the basis $\mathcal{B}_R$, we conclude that, for every $\alpha\in G_u$,
\[
\sum_{i:\,q(\beta_i)=\alpha}c_it_i=0.
\]

On the other hand, since $\sigma \in \Sigma_u$, there exist  elements $\alpha\in G_u$ and $t_0\in R^{\times}$ such that
$\sigma=t_0\cdot\tilde{\alpha}\in q^{-1}(\alpha)$. For each $i$ such that $q(\beta_i)=\alpha$,
we have
\[\sigma=(t_0t_i^{-1})\cdot\beta_i\quad \text{ and }\quad
\widetilde{1}_{B_i}(\sigma)
=(t_0t_i^{-1})^{-1}
=t_0^{-1}t_i.\]
For the remaining indices, we have
$\widetilde{1}_{B_i}(\sigma)=0$. Therefore,
\[
f(\sigma)=\sum_{i=1}^n c_i\widetilde{1}_{B_i}(\sigma)
=\sum_{i:\,q(\beta_i)=\alpha}c_i(t_0^{-1}t_i)
=t_0^{-1}\sum_{i:\,q(\beta_i)=\alpha}c_it_i
=0,
\] and so $f =0$. It follows that $\pi$ is injective.

Now for each $u\in G^{(0)}$, Proposition \ref{prop3.2} implies $V_u$ is a free right $A_R(G^u_u; \Sigma^u_u)$-module with $$\text{rank}(V_u) = |G_u/G^u_u| = |\mathcal{O}(u)|.$$
Therefore $$\textnormal{End}_{A_R(G^u_u; \Sigma^u_u)}(V_u) \cong M_{\mathcal{O}(u)}(A_R(G^u_u; \Sigma^u_u))$$ as $R$-algebras.
\end{proof}

\subsection{Matrix algebras embed into twisted Steinberg algebras}
The remainder of this section investigates an embedding of matrix algebras into twisted Steinberg algebras.

\begin{theorem}\label{maintheo2}
Let $n$ be a positive integer,  $\Sigma \hookrightarrow G$  a discrete twist, and $u\in G^{(0)}$ with $|\mathcal{O}(u)| \ge n$.
There exists an injective $R$-algebra homomorphism 
$$M_n(R)\longrightarrow A_R(G; \Sigma).$$
\end{theorem}
\begin{proof}
Since we identify the unit space $\Sigma^{(0)}$ of $\Sigma$ with $G^{(0)}$ via the homeomorphism induced by the qoutient map $q: \Sigma \to G$, $u \in \Sigma^{(0)}.$ Choose $u_1, u_2, \hdots,u_n \in \mathcal{O}(u)$ with $u_1=u$ and $u_i \not = u_j$ for $i \not=j$. Since $G^{(0)}$ is Hausdorff, there exist compact open subsets $U_1, \ldots, U_n$ of $G^{(0)}$ such that $u_i\in U_i$ for all $i$, and $U_i\cap U_j = \emptyset$ for all $1\le i \neq j\le n$.

For each $i$, choose $\gamma_i \in \Sigma$ such that $r(\gamma_i)=u_i$ and $s(\gamma_i)=u$. By \cite[Corollary~2.3]{ACCCLMRSS}, $\Sigma$ is ample. It follows that there exist compact open bisections $V_1,V_2, \hdots, V_n$ in $\Sigma$ containing $\gamma_1, \gamma_2, \hdots, \gamma_n$, respectively. By multiplying each of the bisections on the left by $U_i$ (and relabeling), we can  ensure $r(V_i) \cap r(V_j) = \varnothing$ for $i \not=j$. We can restrict further by multiplying the intersection of the sources on the right to ensure that for every $i$,  $s(V_i)=W$ where $W \subseteq \Sigma^{(0)}$ is a compact open neighborhood of $u_1$.
For each $i,j \in \{1, \hdots, n\}$, define $e_{ij} = \tilde{1}_{V_iV_j^{-1}} \in A_R(G; \Sigma)$. If $j=k$, then $e_{ij} * e_{kl}=\tilde{1}_{V_iV_l^{-1}}=e_{il}$. If $j \not = k$, then $e_{ij} * e_{kl}=\tilde{1}_{V_i\varnothing V_l^{-1}}=0$. This gives that $e_{ij} * e_{kl}= \delta_{jk}e_{il}$ for all $1\le i, j, k, l\le n$. Then, by the universal property of the matrix $R$-algebra $M_n(R)$, there exists an $R$-algebra homomorphism $\Phi: M_n(R) \to A_R(G;\Sigma)$ such that $ \Phi (E_{ij}) = \tilde{1}_{V_iV_j^{-1}}$ for all $1\le i, j\le n$, where $E_{ij}$ is the matrix unit of $M_n(R)$.

We next claim that $\Phi$ is injective. Indeed, let $x:= \sum^n_{i, j=1} r_{ij} E_{ij}\in M_n(R)$ with $\Phi(x) =0$, where $r_{ij}\in R$.  We then have $$\sum^n_{i, j=1} r_{ij} \tilde{1}_{V_iV_j^{-1}} = \Phi(x) = 0.$$ For each $k, l\in \{1,2, \ldots, n\}$, we note that $$\tilde{1}_{r(V_k)}* \tilde{1}_{V_i V^{-1}_j}* \tilde{1}_{r(V_l)}= \begin{cases}
\tilde{1}_{V_i V^{-1}_j} & \text{if }  k = i ~\text{and}~ j=l,\\
0 & \text{otherwise}\end{cases},$$ so $$r_{kl}\tilde{1}_{V_k V^{-1}_l} = \tilde{1}_{r(V_k)} * (\sum^n_{i, j=1} r_{ij} \tilde{1}_{V_iV_j^{-1}})* \tilde{1}_{r(V_k)} = 0.$$ It follows that $r_{kl} = r_{kl}\tilde{1}_{V_k V^{-1}_l}(\alpha_i\alpha_l^{-1})=0$, and therefore, $\Phi$ is injective, thus finishing the proof.
\end{proof}

As consequence, we obtain a criterion for the commutativity of twisted Steinberg algebras.

\begin{cor}\label{cor:com-TSA}
Let $\Sigma \hookrightarrow G$ be a discrete twist. Then $A_R(G; \Sigma)$ is commutative if and only if  $\Sigma = \textnormal{Iso}(\Sigma)$ and $A_R(G^u_u; \Sigma^u_u)$ is commutative for all $u\in \Sigma^{(0)}$.
\end{cor}
\begin{proof}
($\Longleftarrow$) It immediately follows from Theorem \ref{maintheo2}. 

($\Longrightarrow$) Assume that $A_R(G; \Sigma)$ is commutative. If there exists an element $u\in \Sigma^{(0)}$ such that $|\mathcal{O}(u)|\ge 2$, then by Theorem \ref{maintheo2}, $M_2(R)$ embeds into $A_R(G, \Sigma)$, and so $A_R(G, \Sigma)$ is not commutative. Therefore, $|\mathcal{O}(u)|=1$ for all  $u\in \Sigma^{(0)}$, that is, $\Sigma = \textnormal{Iso}(\Sigma)$. Then, by Proposition \ref{prop3.4}, for every $u\in \Sigma^{(0)}$, there exists a surjective algebra homomorphism $\pi_u: A_R(G, \Sigma)\longrightarrow A_R(G^u_u; \Sigma^u_u)$, and so $A_R(G^u_u; \Sigma^u_u)$ is commutative, thus finishing the proof.
\end{proof}

We next investigate the converse of Theorem \ref{maintheo2}.
To this end, we invoke the celebrated  Amitsur-Levitzki theorem (see \cite[Theorem 1]{amitsur-levitzki}), which states that the full matrix algebra $M_{n}(R)$ over any commutative ring $R$ satisfies the standard polynomial identity 
\begin{equation*}
		s_{2n}=\sum_{\sigma \in S_{2n}} \text{sgn}(\sigma) x_{\sigma(1)}x_{\sigma(2)} \cdots x_{\sigma(2n)}
	\end{equation*}
of degree $2n$, where $S_{2n}$ denotes the symmetric group on $2n$ symbols. Moreover, $M_n(R)$ satisfies no nontrivial polynomial identity of degree less than $2n$. In order to apply this theorem, we must add the hypothesis that the isotropy groups are all abelian.  Combining this with Theorems \ref{maintheo1} and \ref{maintheo2}, we obtain criteria for determining precisely when matrix algebras can be embedded into these twisted Steinberg algebras.

\begin{theorem}\label{maintheo3}
Let $n$ be a positive integer and let $\Sigma \hookrightarrow G$  be a discrete twist such that $\Sigma^u_u$ is an abelian group for all $u\in G^{(0)}$. Then there exists an injective $R$-algebra homomorphism 
$$M_n(R)\longrightarrow A_R(G; \Sigma)$$ if and only if $|\mathcal{O}(u)|\geq n$ for some $u\in G^{(0)}$.
\end{theorem}
\begin{proof}
($\Longleftarrow$) It immediately follows from Theorem \ref{maintheo2}.

($\Longrightarrow$) Assume that $M_n(R)$ can be embedded into $A_R(G; \Sigma)$ and $|\mathcal{O}(u)|\le n-1$ for all $u\in G^{(0)}$. By Theorem \ref{maintheo1}, $A_R(G; \Sigma)$ embeds into $\prod_{u\in \Sigma^{(0)}}M_{|\mathcal{O}(u)|}(A_R(G^u_u; \Sigma^u_u))$, and so $M_n(R)$ can be embedded into $\prod_{u\in \Sigma^{(0)}}M_{|\mathcal{O}(u)|}(A_R(G^u_u; \Sigma^u_u))$.

For each $u\in G^{(0)}$, $\Sigma^u_u$ is an abelian group. By Corollary \ref{cor:iso-gro-alg}, it follows that $A_R(G^u_u; \Sigma^u_u)$ is commutative. The Amitsur-Levitzki theorem (\cite[Theorem 1]{amitsur-levitzki}) says $M_{|\mathcal{O}(u)|}(A_R(G^u_u; \Sigma^u_u))$ satisfies the standard monic
polynomial identity $s_{2|\mathcal{O}(u)|}$ of degree $2|\mathcal{O}(u)|$, and so it satisfies the polynomial identity $s_{2(n-1)}$. It follows that $\prod_{u\in \Sigma^{(0)}}M_{|\mathcal{O}(u)|}(A_R(G^u_u, \Sigma^u_u))$ satisfies the polynomial identity $s_{2(n-1)}$. Since $M_n(R)$ embeds into $\prod_{u\in \Sigma^{(0)}}M_{|\mathcal{O}(u)|}(A_R(G^u_u; \Sigma^u_u))$, $M_n(R)$ satisfies the polynomial identity $s_{2(n-1)}$. On the other hand, by Amitsur-Levitzki theorem, $M_n(R)$ does not satisfy any monic polynomial identity of degree less than $2n$, a contradiction. Therefore, there exists an element $u\in G^{(0)}$ such that $|\mathcal{O}(u)|\ge n$, thus finishing the proof.
\end{proof}

\begin{remark}\label{rem3.9}
It is well known that untwisted Steinberg algebras of ample Hausdorff groupoids are special cases of twisted Steinberg algebras. Consequently, Theorems \ref{maintheo1}, \ref{maintheo2}, and \ref{maintheo3}  hold for untwisted Steinberg algebras of ample Hausdorff groupoids. Moreover, by employing the functor $\text{Ind}_u$ for  untwisted Steinberg algebras of ample groupoids, introduced by Steinberg in \cite[Section 7]{Steinberg} (see \cref{rem3.5}), and adapting the preceding arguments, we can extend these results to untwisted Steinberg algebras of arbitrary ample groupoids that are not necessarily Hausdorff. In this setting, $A_R(G^u_u; \Sigma^u_u)$ is replaced with the group algebra $A_R(G^u_u) \cong R[G^u_u]$. 
\end{remark}

\section{Lie Nilpotent and Solvable Twisted Steinberg Algebras}\label{sec:Lie-nil-sol-TSA}
In this section,  building on the main theorems of Section \ref{sec:embed}, we provide a complete characterization of Lie nilpotency and Lie solvability for twisted Steinberg algebras over unital commutative algebras over an arbitrary field.

\medskip

Let $(\mathcal{L}, [-,-])$ be a Lie algebra over a field $K$.
Define 
\begin{center}
$\mathcal{L}^{(0)}=\mathcal{L}^0=\mathcal{L}$,\quad $\mathcal{L}^{(n)}=[\mathcal{L}^{(n-1)},\quad \mathcal{L}^{(n-1)}]$\quad and\quad $\mathcal{L}^n=[\mathcal{L}, \mathcal{L}^{n-1}]$    
\end{center}
for every integer $n\geq 1$. The Lie algebra $\mathcal{L}$ is said to be 
{\it solvable of derived length} $n$ (respectively, {\it nilpotent of nilpotency class} $n$) if $n$ is the smallest nonnegative integer such that $\mathcal{L}^{(n)}=0$ (respectively, $\mathcal{L}^n=0)$. We denote these invariants by $\text{dl}(\mathcal{L})$ and $\text{cl}(\mathcal{L})$, respectively.

Any associative algebra $\mathcal{A}$ over a field $K$ is a Lie algebra under the Lie bracket $[x,y] = xy - yx$  for all $x,y \in \mathcal{A}$, and is called the {\it associated Lie algebra of} $\mathcal{A}$. The associative algebra $\mathcal{A}$ is said to be {\it Lie solvable of derived length} $n$ (respectively, {\it Lie nilpotent of nilpotency class} $n$) if its associated Lie algebra is solvable of derived length $n$ (respectively, {\it nilpotent of nilpotency class} $n$). If $\mathcal{A}$ is unital, then we denote by $\mathfrak{gl}(n, \mathcal{A})$ the associated Lie algebra of $M_{n}(\mathcal{A})$ with $\mathcal{A}$-basis $\{E_{ij}\ | \ 1 \leq i, j \leq n\}$, where $E_{ij}$ is the unit matrix. 

The following lemma is essential, as it plays an important role in characterizing Lie solvability and Lie nilpotency of twisted Steinberg algebras. 

\begin{lemma} [{\cite[Lemma 1.1]{Nam-Zhang}}]{\label{nam-zhang-lem1.1}} 
Let $K$ be an arbitrary field and $\mathcal{A}$ a unital commutative $K$-algebra. Then the following statements hold:
	
$(1)$ If ${\rm{char}}(K) \neq 2$, then for every integer $n \geq 2$, the Lie algebra $\mathfrak{gl}(n, \mathcal{A})$ is not Lie solvable;

$(2)$ If ${\rm{char}}(K) = 2$, then  $\mathfrak{gl}(2, \mathcal{A})$ is Lie solvable of derived length  $3$ but not Lie nilpotent, and for every integer $n \geq 3$, the Lie algebra $\mathfrak{gl}(n, \mathcal{A})$ is not solvable;

$(3)$ Let $T$ be an index set such that for every $t \in T$ the algebra $\mathcal{A}_{t}$ is a unital commutative algebra over the field $K$, and let $\mathcal{L}=\prod_{t\in T}\mathfrak{gl}(n_{t}, \mathcal{A}_{t})$. If ${\rm{char}}(K)=2$ and if $n_{t} \leq 2$ for every $t \in T$, then $\mathcal{L}$ is solvable, and and its derived length is equal to the supremum of the derived lengths of the associated Lie algebras of $A_{t}$, $t\in T$.	
\end{lemma}

The following theorem provides a criteria for the Lie nilpotency of twisted Steinberg algebras.

\begin{theorem}\label{thm:Lie-nil-TSA}
Let $R$ be a unital commutative algebra over a field $K$ and  let $\Sigma \hookrightarrow G$  be a discrete twist. Then  the following statements hold:

$(1)$ $A_R(G;\Sigma)$ is Lie nilpotent if and only if 
\begin{center}
$\Sigma = \textnormal{Iso}(\Sigma)$ and $\sup\{\textnormal{cl}(A_R(G^u_u; \Sigma^u_u))\mid u\in G^{(0)}\} < \infty.$    
\end{center}

$(2)$ If, in addition, $\Sigma^u_u$ is abelian for every $u\in G^{(0)}$, then $A_R(G;\Sigma)$ is Lie nilpotent if and only if $\Sigma = \textnormal{Iso}(\Sigma)$. In this case, $A_R(G;\Sigma)$ is commutative.
\end{theorem}
\begin{proof}
(1) ($\Longrightarrow$) Assume that $A_R(G;\Sigma)$ is Lie nilpotent. If there exists an element $u\in G^{(0)}$ such that $|\mathcal{O}(u)|\ge 2$, then by Theorem \ref{maintheo2}, $M_2(R)$ embeds into $A_R(G, \Sigma)$. By Lemma \ref{nam-zhang-lem1.1}, $M_2(R)$ is not Lie nilpotent, and so $A_R(G, \Sigma)$ is not Lie nilpotent, a contradiction. It follows that $|\mathcal{O}(u)|=1$ for all $u\in G^{(0)}$, and so 
\begin{center}
$\Sigma = \textnormal{Iso}(\Sigma)$ and $A_R(G; \Sigma) = \bigoplus_{u\in G^{(0)}}A_R(G^u_u; \Sigma^u_u)$.   
\end{center}
This implies that $$\sup\{\textnormal{cl}(A_R(G^u_u; \Sigma^u_u))\mid u\in G^{(0)}\} = \text{cl}(A_R(G; \Sigma)) < \infty.$$

($\Longleftarrow$) Since $\Sigma = \textnormal{Iso}(\Sigma)$, it follows that $A_R(G; \Sigma) = \bigoplus_{u\in G^{(0)}}A_R(G^u_u; \Sigma^u_u)$. Since $\sup\{\textnormal{cl}(A_R(G^u_u; \Sigma^u_u))\mid u\in G^{(0)}\} < \infty$,  it is  straightforward to check that $A_R(G; \Sigma)$ is Lie nilpotent.

(2) Since $\Sigma^u_u$ is abelian for every $u\in G^{(0)}$ and by Corollary \ref{cor:iso-gro-alg}, $A_R(G^u_u; \Sigma^u_u)$ is commutative for every $u\in G^{(0)}$, and so $A_R(G^u_u; \Sigma^u_u)$ is Lie nilpotent of nilpotency class $1$ for every $u\in G^{(0)}$. Combining this with Item $(1)$ yields the desired conclusion, completing the proof.
\end{proof}

Using Remark \ref{rem3.9} and adapting the arguments used in the proof of Theorem \ref{thm:Lie-nil-TSA}, we obtain the following criteria for the Lie nilpotency of untwisted Steinberg algebras of (not necessarily Hausdorf) ample groupoids.

\begin{cor}\label{cor:Lie-nil-SA}
Let $R$ be a unital commutative algebra over a field $K$ and  let $G$  be an ample groupoid. Then  the following statements hold:

$(1)$ $A_R(G)$ is Lie nilpotent if and only if 
\begin{center}
$G = \textnormal{Iso}(G)$ and $\sup\{\textnormal{cl}(R[G^u_u])\mid u\in G^{(0)}\} < \infty.$    
\end{center}

$(2)$ If, in addition, $G^u_u$ is abelian for every $u\in G^{(0)}$, then $A_R(G)$ is Lie nilpotent if and only if $G = \textnormal{Iso}(G)$.  In this case, $A_R(G)$ is commutative.
\end{cor}

The remainder of this section is devoted to investigating the Lie solvability of twisted Steinberg algebras. The following theorem provides criteria for the Lie solvability of twisted Steinberg algebras over a unital commutative algebra $R$ over a field $K$
 of characteristic different from $2$.

\begin{theorem}\label{thm:Lie-sol-TSA1}
Let $R$ be a unital commutative algebra over a field $K$ of characteristic different from $2$, and  let $\Sigma \hookrightarrow G$  be a discrete twist. Then  the following statements hold:

$(1)$ $A_R(G;\Sigma)$ is Lie solvable if and only if 
\begin{center}
$\Sigma = \textnormal{Iso}(\Sigma)$ and $\sup\{\textnormal{dl}(A_R(G^u_u; \Sigma^u_u))\mid u\in G^{(0)}\} < \infty.$    
\end{center}

$(2)$ If, in addition, $\Sigma^u_u$ is abelian for every $u\in G^{(0)}$, then $A_R(G;\Sigma)$ is Lie solvable if and only if $\Sigma = \textnormal{Iso}(\Sigma)$. In this case, $A_R(G;\Sigma)$ is commutative.
\end{theorem}
\begin{proof}
(1) ($\Longrightarrow$) Assume that $A_R(G;\Sigma)$ is Lie solvable. If there exists an element $u\in G^{(0)}$ such that $|\mathcal{O}(u)|\ge 2$, then by Theorem \ref{maintheo2}, $M_2(R)$ embeds into $A_R(G, \Sigma)$. By Lemma \ref{nam-zhang-lem1.1}(1), $M_2(R)$ is not Lie solvable, and so $A_R(G, \Sigma)$ is not Lie solvable, a contradiction. It follows that $|\mathcal{O}(u)|=1$ for all $u\in G^{(0)}$, and so 
\begin{center}
$\Sigma = \textnormal{Iso}(\Sigma)$ and $A_R(G; \Sigma) = \bigoplus_{u\in G^{(0)}}A_R(G^u_u; \Sigma^u_u)$.   
\end{center}
This implies that $$\sup\{\textnormal{dl}(A_R(G^u_u; \Sigma^u_u))\mid u\in G^{(0)}\} = \text{dl}(A_R(G; \Sigma)) < \infty.$$

($\Longleftarrow$) Since $\Sigma = \textnormal{Iso}(\Sigma)$, it follows that $A_R(G; \Sigma) = \bigoplus_{u\in G^{(0)}}A_R(G^u_u; \Sigma^u_u)$. Since $\sup\{\textnormal{dl}(A_R(G^u_u; \Sigma^u_u))\mid u\in G^{(0)}\} < \infty$,  it is  straightforward to check that $A_R(G; \Sigma)$ is Lie solvable.

(2) Since $\Sigma^u_u$ is abelian for every $u\in G^{(0)}$ and by Corollary \ref{cor:iso-gro-alg}, $A_R(G^u_u; \Sigma^u_u)$ is commutative for every $u\in G^{(0)}$, and so $A_R(G^u_u; \Sigma^u_u)$ is Lie solvable of derived length $1$ for every $u\in G^{(0)}$. Combining this with Item $(1)$ yields the desired conclusion, completing the proof.
\end{proof}

Recall that an $R$-algebra $A$ is called a {\it subdirect prouduct} of a family of $R$-algebras $(A_i)_{i\in I}$ if there exists an injective algebra homomorphism $\phi: A \longrightarrow \prod_{i\in I}A_i$ such that $(\pi_i\circ\phi)(A) = A_i$ for all $i\in I$, where $\pi_i: \prod_{i\in I}A_i\longrightarrow A_i$ is the canonical projection.\medskip

The following theorem provides criteria for the Lie solvability of twisted Steinberg algebras over a unital commutative algebra $R$ over a field $K$ of characteristic $2$.

\begin{theorem}\label{thm:Lie-sol-TSA2}
Let $R$ be a unital commutative algebra over a field $K$ of characteristic $2$, and  let $\Sigma \hookrightarrow G$  be a discrete twist. Then  the following statements hold:

$(1)$ $A_R(G;\Sigma)$ is Lie solvable if and only if $|\mathcal{O}(u)|\le 2$ for all $u\in G^{(0)}$, and

\begin{center} $\sup\{\textnormal{dl}(\mathfrak{gl}(|\mathcal{O}(u)|, A_R(G^u_u; \Sigma^u_u)))\mid u\in G^{(0)}\} < \infty.$ \end{center}
In this case, $A_R(G;\Sigma)$ is a subdirect product of a family of $R$-algebras $$(M_{n}(A_R(G^u_u; \Sigma^u_u)))_{u\in G^{(0)}}, \text{ where } n\in \{1, 2\}.$$

$(2)$ If, in addition, $\Sigma^u_u$ is abelian for every $u\in G^{(0)}$, then $A_R(G;\Sigma)$ is Lie solvable if and only if $|\mathcal{O}(u)|\le 2$ for all $u\in G^{(0)}$. In this case, if $A_R(G;\Sigma)$ is not commutative, then its derived length is exactly $3$.
\end{theorem}
\begin{proof}
(1) ($\Longrightarrow$) Assume that $A_R(G;\Sigma)$ is Lie solvable. If there exists an element $u\in G^{(0)}$ such that $|\mathcal{O}(u)|\ge 3$, then by Theorem \ref{maintheo2}, $M_3(R)$ embeds into $A_R(G, \Sigma)$. By Lemma \ref{nam-zhang-lem1.1}(2), $M_3(R)$ is not Lie solvable, and so $A_R(G, \Sigma)$ is not Lie solvable, a contradiction. It follows that $|\mathcal{O}(u)|\le 2$ for all $u\in G^{(0)}$. Then, for each $u\in G^{(0)}$, by Proposition \ref{prop3.4}, there exists a surjective $R$-algebra homomorphism $\pi_u: A_R(G; \Sigma) \longrightarrow M_{|\mathcal{O}(u)|}(A_R(G^u_u; \Sigma^u_u))$, and so $$\text{dl}(\mathfrak{gl}(|\mathcal{O}(u)|, A_R(G^u_u; \Sigma^u_u))) \le \text{dl}(A_R(G; \Sigma))< \infty.$$
Since $|\mathcal{O}(u)|\le 2$ for all $u\in G^{(0)}$, it follows from Proposition \ref{prop3.4} and Theorem \ref{maintheo2} that $A_R(G;\Sigma)$ is a subdirect product of a family of $R$-algebras $(M_{n}(A_R(G^u_u; \Sigma^u_u)))_{u\in G^{(0)}}$, where  $n\in \{1, 2\}.$

$(\Longleftarrow)$ By Theorem \ref{maintheo1}, $A_R(G; \Sigma)$ can be embedded into $\prod_{u\in \Sigma^{(0)}}M_{|\mathcal{O}(u)|}(A_R(G^u_u; \Sigma^u_u))$. By our hypothesis, $\prod_{u\in \Sigma^{(0)}}M_{|\mathcal{O}(u)|}(A_R(G^u_u; \Sigma^u_u))$ is Lie solvable. It follows that $A_R(G; \Sigma)$ is also Lie solvable.

(2)  Since $\Sigma^u_u$ is abelian for every $u\in G^{(0)}$, it follows from Corollary \ref{cor:iso-gro-alg} that $A_R(G^u_u; \Sigma^u_u)$ is commutative for every $u\in G^{(0)}$, and hence, is Lie solvable of derived length $1$. By Lemma \ref{nam-zhang-lem1.1}(2), $\mathfrak{gl}(|\mathcal{O}(u)|, A_R(G^u_u; \Sigma^u_u))$ is Lie solvable for every $u\in G^{(0)}$, with derived length exactly $3$ whenever $|\mathcal{O}(u)|=2$. Combining this with Item $(1)$ and Lemma \ref{nam-zhang-lem1.1}, we obtain the desired conclusion, completing the proof.
\end{proof}

Using Remark \ref{rem3.9} and adapting the arguments used in the proof of Theorems \ref{thm:Lie-sol-TSA1} and \ref{thm:Lie-sol-TSA2}, we obtain the following criteria for the Lie solvability of untwisted Steinberg algebras of (not necessarily Hausdorf) ample groupoids.

\begin{cor}\label{cor:Lie-sol-SA}
Let $R$ be a unital commutative algebra over a field $K$ and  let $G$  be an ample groupoid. Then  the following statements hold:

$(1)$ For $\textnormal{char}(K)\neq 2$, $A_R(G)$ is Lie solvable if and only if $G = \textnormal{Iso}(G)$ and $\sup\{\textnormal{dl}(R[G^u_u])\mid u\in G^{(0)}\} < \infty.$  
If, in addition, $G^u_u$ is abelian for every $u\in G^{(0)}$, then $A_R(G)$ is Lie solvable if and only if $G = \textnormal{Iso}(G)$.  In this case, $A_R(G)$ is commutative.

$(2)$ For $\textnormal{char}(K) = 2$, $A_R(G)$ is Lie solvable if and only if $|\mathcal{O}(u)|\le 2$ for all $u\in G^{(0)}$, and $\sup\{\textnormal{dl}(\mathfrak{gl}(|\mathcal{O}(u)|, R[G^u_u]))\mid u\in G^{(0)}\} < \infty.$ If, in addition, $G^u_u$ is abelian for every $u\in G^{(0)}$, then $A_R(G)$ is Lie solvable if and only if $|\mathcal{O}(u)|\le 2$ for all $u\in G^{(0)}$. In this case, if $A_R(G)$ is not commutative, then its derived length is exactly $3$.
\end{cor}

We note that Passi, Passman, and Sehgal established criteria for the Lie nilpotency and Lie solvability of group algebras over arbitrary fields in \cite{PASSI-PASSMAN-SEHGAL}.

\section{Applications}\label{sec:appl}
In this section, building on the results of Section \ref{sec:Lie-nil-sol-TSA}, we provide a complete characterization of Lie nilpotency and Lie solvability for Kumjian-Pask algebras (Theorem \ref{thm:nil-sol-KP}) and Leavitt labelled path algebras (Theorems \ref{thm:nil-LLPA} and \ref{thm:sol-LLPA}).

\subsection{Higher-rank graph algebras}
\label{subsec:highrank}
In this subsection, we apply our main results of Section \ref{sec:Lie-nil-sol-TSA} to Kumjian-Pask algebras associated $k$-graphs, introduced in \cite{ACaHR}.  For a positive integer $k$, we view the additive semigroup $\mathbb{N}^k$ as a category with one object. A \textit{graph of rank} $k$ or $k$-graph is a countable category $\Lambda = (\Lambda^0, \Lambda, s, r)$ together with a functor 
$d: \Lambda \longrightarrow \mathbb{N}^k$, called \textit{the degree map}, satisfying the following factorisation property: if $\lambda\in \Lambda$ and $d(\lambda) = m + n$ for some $m, n\in \mathbb{N}^k$, then there are unique $\mu, \nu\in \Lambda$ such that $d(\mu) = m$, $d(\nu) = n$ and $\lambda = \mu\nu$. The functor $d$ is called the \textit{degree functor} and $d(\lambda)$ is called the \textit{degree} of $\lambda$. Using the unique factorisation property, we identify the set of objects
$\Lambda^0$ with the set of morphisms of degree $0$, that means, $\Lambda^0 = \{\lambda \in \Lambda\mid d(\lambda) = 0\}$. Then, for $n\in \mathbb{N}^k$, we write $\Lambda^n := d^{-1}(n)$, and call the elements $\lambda$ of $\Lambda^n$ \textit{paths of degree n from $s(\lambda)$ to $r(\lambda)$}. For $v\in \Lambda^0$, $v\Lambda^n$  denotes the set of paths of degree $n$ with range $v$;  $v\Lambda$  is the set of all paths with range $v$; $\Lambda^n v$ is the set of paths of degree $n$ with source $v$; $\Lambda v$ is the set of paths with source $v$. This means paths $\mu$ and $\nu$ are composable to become a path $\mu\nu$ when 
\begin{equation}
    \label{conv:souther}
    s(\mu) = r(\nu).
\end{equation}We say that $\Lambda$ is \textit{row-finite} if $v\Lambda^n$ is finite for every $v \in \Lambda^0$ and $n\in \mathbb{N}^k$; we say that $\Lambda$ \textit{has no sources} if  $v\Lambda^n$ is nonempty for every $v \in \Lambda^0$ and $n\in \mathbb{N}^k$.

An important example is the $k$-graph $\Omega_k$ defined as a set by $\Omega_k =\{(m, n)\in \mathbb{N}^k\times \mathbb{N}^k\mid m\le n\}$ with $d(m, n) = n-m$, $\Omega_k^0 = \mathbb{N}^k$, $r(m, n) = m$, $s(m,n) = n$ and $(m, n) (n, p) = (m, p)$.

In \cite{ACaHR} Aranda Pino et al. introduced the Kumjian-Pask algebra of a higher-rank graph as the algebraic version of higher-rank graph $C^*$-algebras \cite{KP2000NYJM}.

\begin{definition}
Let $\Lambda$ be a row-finite $k$-graph without sources and $R$ a unital commutative ring. The \textit{Kumjian-Pask $K$-algebra} $KP_R(\Lambda)$ of $\Lambda$ is the $R$-algebra generated by $\Lambda \cup \Lambda^*$	subject to the relations:

\begin{itemize}
\item[(KP1)] $v w = \delta_{v, w} w$ for all $v, w\in \Lambda^0$;

\item[(KP2)] $\lambda\mu = \lambda\circ\mu$ and $\mu^*\lambda^* = (\lambda\circ\mu)^*$ for all $\lambda,\, \mu\in \Lambda$ with $r(\mu) = s(\lambda)$;

\item[(KP3)] $\lambda^* \mu = \delta_{\lambda, \mu} s(\lambda)$ for all $\lambda,\, \mu\in \Lambda$ with $d(\mu) = d(\lambda)$;

\item[(KP4)] $v= \sum_{\lambda\in v\Lambda^n}\lambda\lambda^*$ for all $v\in \Lambda^0$ and all $n\in \mathbb{N}^k\setminus\{0\}$;
\end{itemize}
where $\delta$ is the Kronecker delta.
\end{definition}

Let $\Lambda$ be a row-finite $k$-graph without sources. Following \cite[Section 2]{KP2000NYJM}, an \textit{infinite path} in $\Lambda$ is a degree-preserving functor $x: \Omega_k\longrightarrow \Lambda$. Denote the set of all infinite paths by $\Lambda^{\infty}$. We write $x(m)$ for the vertex $x(m, m)$. Then the range of an infinite path $x$ is the vertex
$r(x) := x(0)$.

For $\lambda\in \Lambda$, set $Z(\lambda) = \{x\in \Lambda^{\infty}\mid x(0, d(\lambda))= \lambda\}$. Then $\{Z(\lambda)\mid \lambda\in \Lambda\}$ is a basis
for a topology, and we equip $\Lambda^{\infty}$ with this topology. Then $\Lambda^{\infty}$ is a totally disconnected,
locally compact Hausdorff space, and each $Z(\lambda)$ is compact and open. For $p\in \mathbb{N}^k$ define 
\begin{center}
$\sigma^p: \Lambda^{\infty} \longrightarrow \Lambda^{\infty}$ by $\sigma^p(x)(m,n) = x(m+p, n+p)$.    
\end{center} 
Kumjian and Pask defined the boundary path groupoid 
$G_{\Lambda}$ in \cite{KP2000NYJM} as follows:
\[G_{\Lambda} = \{(x, m-n, y)\in\Lambda^{\infty}\times \mathbb{Z}^k\times \Lambda^{\infty}\mid \sigma^m(x) =\sigma^n(y) \}.\] Then $G_{\Lambda}$  is a groupoid with composition and inverse given by
\begin{center}
$(x, l, y) (y, m, z) = (x, l+m, z)$ and $(x, l, y)^{-1} = (y, -l, x)$.	
\end{center}
For $\mu, \nu\in \Lambda$ with $s(\mu) = s(\nu)$ set \[Z(\mu, \nu) = \{(\mu z, d(\mu)-d(\nu), \nu z)\mid z\in Z(s(\mu))\}.\] Then $\{Z(\mu, \nu)\mid \mu, \nu\in \Lambda, \, s(\mu) = s(\nu)\}$
is a basis for a topology on $G_{\Lambda}$. Then $G_{\Lambda}$ is an ample Hausdorff groupoid (see \cite[Proposition 2.8]{KP2000NYJM}). The unit space $G_{\Lambda}^{(0)}$ is $\{(x, 0, x)\mid x\in \Lambda^{\infty}\}$, which we identify with $\Lambda^{\infty}$; the identification takes $Z(\mu, \mu)$ to $Z(\mu)$. 

$G_{\Lambda}$ has unit space the infinite path space $\Lambda^{^\infty}$ and consists of elements that are shift tail equlivalent with lag $n \in \mathbb{N}^k$.   
So the orbit of an element $x \in \Lambda^{\infty}$ is the set of infinite paths that are shift-tale equivalent to $x$ with some lag $n$.  The isotropy groups are always subgroups of $\mathbb{Z}^k$ and hence are abelian.

The Kumjian-Pask algebra $KP_R(\Lambda)$ of $\Lambda$ is isomorphic to the Steinberg algebra of its boundary path groupoid $G_{\Lambda}$, see for example,  \cite{CLARK2017364} for the details. We can also consider \emph{twisted Kumjian-Pask algebras}, as described in \cite{ACCLMR}, where the boundary path groupoid $G_{\Lambda}$ is twisted by a 2-cocycle. 

We will call paths of degree $e_i \in \mathbb{N}^k$, the $k$-tuple with 1 in the $i^{th}$ spot and 0 in every other coordinate, \emph{edges}.   We also say two edges with differing degree have \emph{different colors}.  Finally, we call an edge whose source and range agree a \emph{loop}.  See 
\cite{HRSW} for details on defining a $k$-graph from its edge skeleton.  In all of our examples, it turns out there is only one complete set of commuting squares, so the skeletons we provide uniquely determine $k$-graphs.   

\bigskip

\noindent \textbf{Every orbit is of size 1}.  Assume every orbit in $G_{\Lambda}$ has size $1$. Fix $x \in \Lambda^{\infty}$, and let 
\[
V = \{r(\sigma^n(x)) \mid n \in \mathbb{N}^k\}\]
where $\sigma$ is the shift map.  
Since  $\sigma^n(x) \in \mathcal{O}(x) = \{x\}$, we must have $V = \{v\}$, where $v = r(x)$.
We claim no edge $e$ can have $s(e) = v$ and $r(e) = w \neq v$: otherwise $ex \in \mathcal{O}(x)$ with $r(ex) = w \neq v$, contradicting $|\mathcal{O}(x)| = 1$. Likewise, we claim no edge $e$ can have $s(e) = u \neq v$ and $r(e) = v$. To see this, since $\Lambda$ has no sources, there exists $y \in \Lambda^{\infty}$ with $r(y) = u$, and then $ey \in \mathcal{O}(y)$ has $r(ey) = v \neq u$, contradicting $|\mathcal{O}(y)| = 1$. 

Again, since $\Lambda$ has no sources, $v$ has at least one loop of each color $i$. It cannot have two distinct loops $f, g \in \Lambda^{\mathbf{e}_i}$: otherwise $f^m g x$ for each $m \ge 0$ would be distinct elements of $\mathcal{O}(x)$. With a single loop of each color, the factorisation rules are uniquely determined, so the component has the skeleton below.  Thus $G_{\Lambda}$ consists of clopen sets each isomorphic to  $\mathbb{Z}^k$.
$$\begin{tikzpicture}[
    vertex/.style={circle, fill=black, inner sep=2.8pt},
    midarrow/.style={
        postaction={decorate},
        decoration={
            markings,
            mark=at position 0.52 with {\arrow{Stealth[length=6pt, width=4.5pt]}}
        }
    }
]
    \node[vertex, label={[font=\large]below:$ $}] (v) at (0,0) {};
    \draw[blue, very thick, solid, midarrow] (v) 
        to[out=145, in=105, looseness=38] node[above left, pos=0.5, font=\large] {$ $} (v);
    \draw[red, very thick, dashed, midarrow] (v) 
        to[out=90, in=50, looseness=38] node[above right, pos=0.5, font=\large] {$ $} (v);
    \draw[teal, very thick, dotted, midarrow] (v) 
        to[out=35, in=-5, looseness=38] node[right, pos=0.5, font=\large] {$ $} (v);
    \foreach \angle in {-22, -32, -42} {
        \fill[black] (\angle:1cm) circle (1.1pt);
    }
    \draw[ck, midarrow] (v)
        to[out=-55, in=-95, looseness=38] node[below right, pos=0.5, font=\large] {$ $} (v);
\end{tikzpicture}$$


\noindent \textbf{Every orbit is of size 1 or 2}. Assume every orbit has at most two elements. Fix $x \in \Lambda^{\infty}$, so $|\mathcal{O}(x)| \le 2$, and let $V = \{r(y) \mid y \in \mathcal{O}(x)\}$. Then $|V| \le |\mathcal{O}(x)| \le 2$.
First observe that for any $u \in V$ and any color $i$, there cannot be two distinct edges $f, g \in \Lambda^{\mathbf{e}_i}$  both having source and range $u$: picking $y \in \mathcal{O}(x)$ with $r(y) = u$, the paths $f^m g y$ for each $m \ge 0$ would be distinct elements of $\mathcal{O}(x)$, contradicting $|\mathcal{O}(x)| \le 2$. Moreover, no edge $e$ can have $s(e) \in V$ and $r(e) \notin V$; otherwise picking $y \in \mathcal{O}(x)$ with $r(y) = s(e)$ gives $e y \in \mathcal{O}(x)$ with $r(e y) = r(e) \notin V$, contradicting the definition of $V$.

If $|V| = 1$, say $V = \{v\}$, then $x$ is the only element of  $\mathcal{O}(x)$ and it has range $v$. Since no edge with source $v$ leaves $V$ and $v$ has at most one loop of each color, there is a unique loop of each color at $v$. This corresponds to the connected component above with a single vertex and $k$ loops.

If $|V| = 2$, say $V = \{w, v\}$, then $|\mathcal{O}(x)| = 2$ with one infinite path $x_w$ with range $w$ and one infinite path $x_v$ with range $v$ that are shift-tail equivalent. 
So there must be at least one edge between $v$ and $w$.
Furthermore, there cannot be two edges of the same color whose  sources and ranges are equal respectively to either $v$ and/or $w$, since this would give rise to two distinct infinite paths in the orbit with the same range.  

Recalling that each vertex must be the source of an edge of every color, we have the following possible families, where factorisation is uniquely determined in each:

\begin{enumerate}

\item A non-empty set of $m$ colors pairs an edge from $w$ to $v$ with an edge from $v$ to $w$, and the remaining $k-m$ colors are loops at both $w$ and $v$.  There can be no other vertices in the graph the connect to this subgraph.  Thus the skeletons are as in the graphs below where the colors can be permuted.  

\bigskip
\begin{center}
\begin{tikzpicture}[
    vertex/.style={circle, fill=black, inner sep=2.8pt},
    midarrow/.style={
        postaction={decorate},
        decoration={
            markings,
            mark=at position 0.52 with {\arrow{Stealth[length=6pt, width=4.5pt]}}
        }
    }
]

    \node[vertex, label={[font=\large]below:$ $}] (w) at (0,0) {};
    \node[vertex, label={[font=\large]below:$ $}] (v) at (4.5,0) {};


    \draw[blue, very thick, solid, midarrow] (w) 
        to[out=105, in=140, looseness=38] node[above left, pos=0.5, font=\large] {$g_1$} (w);

    \draw[red, very thick, dashed, midarrow] (w) 
        to[out=155, in=190, looseness=38] node[left, pos=0.5, font=\large] {$g_2$} (w);

    \foreach \angle in {213, 222.5, 232} {
        \fill[black] ([shift=(\angle:1cm)]w) circle (1.1pt);
    }

    \draw[ckm1, midarrow] (w) 
        to[out=250, in=285, looseness=38] node[below, pos=0.5, font=\large] {$g_{k-1}$} (w);


    \draw[ck, midarrow] (w) 
        to[bend left=22] node[above, pos=0.45, yshift=-1.5pt, font=\large] {$e_k$} (v);

    \draw[ck, midarrow] (v) 
        to[bend left=22] node[below, pos=0.45, yshift=1.5pt, font=\large] {$f_k$} (w);


    \draw[blue, very thick, solid, midarrow] (v) 
        to[out=75, in=40, looseness=38] node[above right, pos=0.5, font=\large] {$h_1$} (v);

    \draw[red, very thick, dashed, midarrow] (v) 
        to[out=25, in=-10, looseness=38] node[right, pos=0.5, font=\large] {$h_2$} (v);

    \foreach \angle in {-33, -42.5, -52} {
        \fill[black] ([shift=(\angle:1cm)]v) circle (1.1pt);
    }

    \draw[ckm1, midarrow] (v) 
        to[out=-70, in=-105, looseness=38] node[below, pos=0.5, font=\large] {$h_{k-1}$} (v);

\end{tikzpicture}

\bigskip

\begin{tikzpicture}[
    vertex/.style={circle, fill=black, inner sep=2.8pt},
    midarrow/.style={
        postaction={decorate},
        decoration={
            markings,
            mark=at position 0.52 with {\arrow{Stealth[length=6pt, width=4.5pt]}}
        }
    }
]

    \node[vertex, label={[font=\large]below:$ $}] (w) at (0,0) {};
    \node[vertex, label={[font=\large]below:$ $}] (v) at (5,0) {};


    \draw[blue, very thick, solid, midarrow] (w) 
        to[out=120, in=155, looseness=38] node[above left, pos=0.5, font=\large] {$g_1$} (w);

    \foreach \angle in {186, 196.5, 207} {
        \fill[black] ([shift=(\angle:1cm)]w) circle (1.1pt);
    }

    \draw[ckm2, midarrow] (w) 
        to[out=235, in=270, looseness=38] node[below, pos=0.5, font=\large] {$g_{k-2}$} (w);


    \draw[ckm1, midarrow] (w) 
        to[bend left=42] node[above, pos=0.45, yshift=-1.5pt, font=\large] {$e_{k-1}$} (v);

    \draw[ck, midarrow] (w) 
        to[bend left=16] node[above, pos=0.45, yshift=-2pt, font=\large] {$e_k$} (v);

    \draw[ckm1, midarrow] (v) 
        to[bend left=16] node[below, pos=0.45, yshift=1.5pt, font=\large] {$f_{k-1}$} (w);

    \draw[ck, midarrow] (v) 
        to[bend left=42] node[below, pos=0.45, yshift=1.5pt, font=\large] {$f_k$} (w);


    \draw[blue, very thick, solid, midarrow] (v) 
        to[out=60, in=25, looseness=38] node[above right, pos=0.5, font=\large] {$h_1$} (v);

    \foreach \angle in {-6, -16.5, -27} {
        \fill[black] ([shift=(\angle:1cm)]v) circle (1.1pt);
    }

    \draw[ckm2, midarrow] (v) 
        to[out=-55, in=-90, looseness=38] node[below, pos=0.5, font=\large] {$h_{k-2}$} (v);

\end{tikzpicture}

\bigskip

$\vdots$

\bigskip
\begin{tikzpicture}[
    vertex/.style={circle, fill=black, inner sep=2.8pt},
    midarrow/.style={
        postaction={decorate},
        decoration={
            markings,
            mark=at position 0.52 with {\arrow{Stealth[length=6pt, width=4.5pt]}}
        }
    }
]

    \node[vertex, label={[font=\large]left:$ $}] (w) at (0,0) {};
    \node[vertex, label={[font=\large]right:$ $}] (v) at (5.5,0) {};


    \draw[blue, very thick, solid, midarrow] (w)
        .. controls (1.8, 2.35) and (3.7, 2.35) .. (v);

    \draw[red, very thick, dashed, midarrow] (w)
        .. controls (1.8, 1.75) and (3.7, 1.75) .. (v);

    \draw[teal, very thick, dotted, midarrow] (w)
        .. controls (1.8, 1.15) and (3.7, 1.15) .. (v);

    \foreach \y in {0.44, 0.56, 0.68} {
        \fill[black] (2.75, \y) circle (1.1pt);
    }

    \draw[ck, midarrow] (w)
        .. controls (1.8, 0.35) and (3.7, 0.35) .. (v);


    \draw[blue, very thick, solid, midarrow] (v)
        .. controls (3.7, -0.35) and (1.8, -0.35) .. (w);

    \draw[red, very thick, dashed, midarrow] (v)
        .. controls (3.7, -0.75) and (1.8, -0.75) .. (w);

    \draw[teal, very thick, dotted, midarrow] (v)
        .. controls (3.7, -1.15) and (1.8, -1.15) .. (w);

    \foreach \y in {-1.17, -1.31, -1.45} {
        \fill[black] (2.75, \y) circle (1.1pt);
    }

    \draw[ck, midarrow] (v)
        .. controls (3.7, -2.35) and (1.8, -2.35) .. (w);

\end{tikzpicture}
\end{center}

\item The orbit consists of a loop of every color with source  $v$, while at $w$ some non-empty set of $m$ colors goes from  edges with source $v$ and range $w$, and for the remaining $k-m$ colors, there are loops at $w$. Thus the possible skeletons when we restrict to the orbit are as in the graphs below where the colors can be permuted.  

\bigskip

\begin{center}   
\begin{tikzpicture}[
    vertex/.style={circle, fill=black, inner sep=2.8pt},
    midarrow/.style={
        postaction={decorate},
        decoration={
            markings,
            mark=at position 0.52 with {\arrow{Stealth[length=6pt, width=4.5pt]}}
        }
    }
]

    \node[vertex, label={[font=\large]below:$ $}] (w) at (0,0) {};
    \node[vertex, label={[font=\large]below:$ $}] (v) at (4.5,0) {};


    \draw[blue, very thick, solid, midarrow] (w) 
        to[out=105, in=140, looseness=38] node[above left, pos=0.5, font=\large] {$g_1$} (w);

    \draw[red, very thick, dashed, midarrow] (w) 
        to[out=155, in=190, looseness=38] node[left, pos=0.5, font=\large] {$g_2$} (w);

    \foreach \angle in {213, 222.5, 232} {
        \fill[black] ([shift=(\angle:1cm)]w) circle (1.1pt);
    }

    \draw[ckm1, midarrow] (w) 
        to[out=250, in=285, looseness=38] node[below, pos=0.5, font=\large] {$g_{k-1}$} (w);


    \draw[ck, midarrow] (v) 
        -- node[above, pos=0.5, font=\large] {$f_k$} (w);


    \draw[blue, very thick, solid, midarrow] (v) 
        to[out=80, in=45, looseness=38] node[above right, pos=0.5, font=\large] {$e_1$} (v);

    \draw[red, very thick, dashed, midarrow] (v) 
        to[out=35, in=0, looseness=38] node[right, pos=0.5, font=\large] {$e_2$} (v);

    \draw[teal, very thick, dotted, midarrow] (v) 
        to[out=-10, in=-45, looseness=38] node[below right, pos=0.5, font=\large] {$e_3$} (v);

    \foreach \angle in {-53, -60, -67} {
        \fill[black] ([shift=(\angle:1cm)]v) circle (1.1pt);
    }

    \draw[ck, midarrow] (v) 
        to[out=-75, in=-110, looseness=38] node[below, pos=0.5, font=\large] {$e_k$} (v);

\end{tikzpicture}


\bigskip
\begin{tikzpicture}[
    vertex/.style={circle, fill=black, inner sep=2.8pt},
    midarrow/.style={
        postaction={decorate},
        decoration={
            markings,
            mark=at position 0.52 with {\arrow{Stealth[length=6pt, width=4.5pt]}}
        }
    }
]

    \node[vertex, label={[font=\large]below:$ $}] (w) at (0,0) {};
    \node[vertex, label={[font=\large]below:$ $}] (v) at (5,0) {};


    \draw[blue, very thick, solid, midarrow] (w) 
        to[out=120, in=155, looseness=38] node[above left, pos=0.5, font=\large] {$g_1$} (w);

    \foreach \angle in {186, 196.5, 207} {
        \fill[black] ([shift=(\angle:1cm)]w) circle (1.1pt);
    }

    \draw[ckm2, midarrow] (w) 
        to[out=235, in=270, looseness=38] node[below, pos=0.5, font=\large] {$g_{k-2}$} (w);


    \draw[ckm1, midarrow] (v) 
        to[bend right=25] node[above, pos=0.5, font=\large] {$f_{k-1}$} (w);

    \draw[ck, midarrow] (v) 
        to[bend left=25] node[below, pos=0.5, font=\large] {$f_k$} (w);


    \draw[blue, very thick, solid, midarrow] (v) 
        to[out=80, in=45, looseness=38] node[above right, pos=0.5, font=\large] {$e_1$} (v);

    \draw[red, very thick, dashed, midarrow] (v) 
        to[out=35, in=0, looseness=38] node[right, pos=0.5, font=\large] {$e_2$} (v);

    \draw[teal, very thick, dotted, midarrow] (v) 
        to[out=-10, in=-45, looseness=38] node[below right, pos=0.5, font=\large] {$e_3$} (v);

    \foreach \angle in {-53, -60, -67} {
        \fill[black] ([shift=(\angle:1cm)]v) circle (1.1pt);
    }

    \draw[ck, midarrow] (v) 
        to[out=-75, in=-110, looseness=38] node[below, pos=0.5, font=\large] {$e_k$} (v);

\end{tikzpicture}

\bigskip

$\vdots$

\bigskip

\hspace{.45in}\begin{tikzpicture}[
    vertex/.style={circle, fill=black, inner sep=2.8pt},
    midarrow/.style={
        postaction={decorate},
        decoration={
            markings,
            mark=at position 0.52 with {\arrow{Stealth[length=6pt, width=4.5pt]}}
        }
    }
]

    \node[vertex, label={[font=\large]below:$ $}] (w) at (0,0) {};
    \node[vertex, label={[font=\large]below:$ $}] (v) at (5,0) {};


    \draw[blue, very thick, solid, midarrow] (v) 
        to[out=80, in=45, looseness=38] node[above right, pos=0.5, font=\large] {$ $} (v);

    \draw[red, very thick, dashed, midarrow] (v) 
        to[out=35, in=0, looseness=38] node[right, pos=0.5, font=\large] {$ $} (v);

    \draw[teal, very thick, dotted, midarrow] (v) 
        to[out=-10, in=-45, looseness=38] node[below right, pos=0.5, font=\large] {$ $} (v);

    \foreach \angle in {-53, -60, -67} {
        \fill[black] ([shift=(\angle:1cm)]v) circle (1.1pt);
    }

    \draw[ck, midarrow] (v) 
        to[out=-75, in=-110, looseness=38] node[below, pos=0.5, font=\large] {$ $} (v);


    \draw[blue, very thick, solid, midarrow] (v) 
        to[bend right=50] node[above, pos=0.42, yshift=-4.5pt, font=\large] {$ $} (w);

    \draw[red, very thick, dashed, midarrow] (v) 
        to[bend right=22] node[above, pos=0.42, yshift=-6pt, font=\large] {$ $} (w);

    \draw[teal, very thick, dotted, midarrow] (v) 
        to[bend left=6] node[above, pos=0.42, yshift=-4.5pt, font=\large] {$ $} (w);

    \foreach \y in {-0.42, -0.60, -0.78} {
        \fill[black] (2.5, \y) circle (1.1pt);
    }

    \draw[ck, midarrow] (v) 
        to[bend left=48] node[below, pos=0.42, yshift=1.5pt, font=\large] {$ $} (w);
\end{tikzpicture}
\end{center}
\bigskip

In this situation, the above skeletons demonstrate the $k$-graph restricted to the orbit.  The graph could also have a vertex in the graph that is the base of a finite number of such subgraphs as in the skeleton below. It is here where our hypothesis of row-finite becomes important. 

\begin{center}
\begin{center}
\begin{tikzpicture}[
    vertex/.style={circle, fill=black, inner sep=2.8pt},
    midarrow/.style={
        postaction={decorate},
        decoration={
            markings,
            mark=at position 0.52 with {\arrow{Stealth[length=6pt, width=4.5pt]}}
        }
    }
]

    \node[vertex, label={[font=\large]below:$ $}] (w) at (0,0) {};

    \foreach \ang in {135, 25, 255} {
        \begin{scope}[rotate=\ang]
            \node[vertex, label={[font=\large]below:$ $}] (v) at (5,0) {};


            \draw[blue, very thick, solid, midarrow] (v) 
                to[out=80, in=45, looseness=38] (v);

            \draw[red, very thick, dashed, midarrow] (v) 
                to[out=35, in=0, looseness=38] (v);

            \draw[teal, very thick, dotted, midarrow] (v) 
                to[out=-10, in=-45, looseness=38] (v);

            \foreach \angle in {-53, -60, -67} {
                \fill[black] ([shift=(\angle:1cm)]v) circle (1.1pt);
            }

            \draw[ck, midarrow] (v) 
                to[out=-75, in=-110, looseness=38] (v);


            \draw[blue, very thick, solid, midarrow] (v) 
                to[bend right=50] (w);

            \draw[red, very thick, dashed, midarrow] (v) 
                to[bend right=22] (w);

            \draw[teal, very thick, dotted, midarrow] (v) 
                to[bend left=6] (w);

            \foreach \y in {-0.42, -0.60, -0.78} {
                \fill[black] (2.5, \y) circle (1.1pt);
            }

            \draw[ck, midarrow] (v) 
                to[bend left=48] (w);
        \end{scope}
    }

    \foreach \ang in {-28, -40, -52} {
        \fill[black] (\ang:3.2) circle (1.4pt);
    }

    \node[vertex] at (0,0) {};
\end{tikzpicture}
\end{center}

\end{center}

\end{enumerate}

Combining these observations with Theorems \ref{thm:Lie-nil-TSA}, \ref{thm:Lie-sol-TSA1}, and \ref{thm:Lie-sol-TSA2}, we provide a complete characterization of Lie nilpotency and Lie solvability for Kumjian-Pask algebras.

\begin{theorem}\label{thm:nil-sol-KP}
Let $R$ be a unital commutative algebra over a field $K$, let $\Lambda$ be a row-finite $k$-graph with no sources, and let $G_\Lambda$ be its boundary path groupoid. Then the following statements hold:

$(1)$ KP$_R(\Lambda)$ is Lie nilpotent if and only if every orbit of $G_\Lambda$ consists of exactly one element. In this case, $KP_R(\Lambda) \cong R[x^{-1}_k, \hdots, x^{-1}_k, x_1, \hdots, x_k]^{(\Lambda^{\infty})}$;

$(2)$ For $\textnormal{K} \neq 2$, $KP_R(\Lambda)$ is Lie solvable if and only if every orbit of $G_\Lambda$ consists of exactly one element. In this case, $KP_R(\Lambda) \cong R[x^{-1}_k, \hdots, x^{-1}_k, x_1, \hdots, x_k]^{(\Lambda^{\infty})}$;

$(3)$ For $\textnormal{K}=2$, $KP_R(\Lambda)$ is Lie solvable if and only if every orbit of $G_\Lambda$ has at most two elements. In this case, if $KP_R(\Lambda)$ is not commutative, then its derived length is exactly $3$.
\end{theorem}
\begin{proof}
It immediately follows from Theorems \ref{thm:Lie-nil-TSA}, \ref{thm:Lie-sol-TSA1}, and \ref{thm:Lie-sol-TSA2}, together with the note that $R[\mathbb{Z}^k]\cong R[x^{-1}_k, \hdots, x^{-1}_k, x_1, \hdots, x_k]$.   
\end{proof}

\subsection{Leavitt Labelled path algebras} 
In this subsection, we apply our main results of Section \ref{sec:Lie-nil-sol-TSA} to Leavitt labelled path algebras. We begin this section by recalling some notions and notes of labelled spaces and Leavitt labelled path algebras, following \cite{BatesPask:caolg, BCGW:lpaolg}.

A (directed) graph \(E=(E^0,E^1,r,s)\) consists of a nonempty set \(E^0\) of
vertices, a set \(E^1\) of edges, and range and source maps $
r,s:E^1\longrightarrow E^0.$
A path of length \(n\geq1\) in \(E\) is a sequence
\(\lambda=\lambda_1\lambda_2\cdots\lambda_n\) of edges such that
\[
r(\lambda_i)=s(\lambda_{i+1})
\quad\text{for all } i=1,\ldots,n-1.
\]
Note that our convention for paths in directed graphs follows what is sometimes called the ``northern convention''.   When directed graphs are viewed as 1-graphs, a special case of higher-rank graphs, paths are defined as in \cref{subsec:highrank}, meaning the arrows go in the opposite direction.  
We write \(|\lambda|=n\) for the length of \(\lambda\), and we regard vertices
as paths of length \(0\). The set of paths of length \(n\) is denoted by
\(E^n\), and
\[
E^*=\bigcup_{n\geq0}E^n.
\]
The set of infinite paths is denoted by \(E^\infty\).

A labelled graph consists of a graph \(E\) together with a surjective labelling
map
\[
\mathcal L:E^1\longrightarrow\mathcal A,
\]
where \(\mathcal A\) is a fixed nonempty set, called the alphabet, and whose
elements are called letters. We denote by \(\mathcal A^*\) the set of all finite
words over \(\mathcal A\), including the empty word \(\omega\), and by
\(\mathcal A^\infty\) the set of all infinite words over \(\mathcal A\). We
regard \(\mathcal A^*\) as a monoid under concatenation. Thus, if
\(\alpha\in\mathcal A^*\setminus\{\omega\}\) and \(n\in\mathbb N^*\), then
\(\alpha^n\) denotes the word obtained by concatenating \(\alpha\) with itself
\(n\) times, and \(\alpha^\infty\in\mathcal A^\infty\) denotes the infinite
concatenation of \(\alpha\).

The labelling map extends in the usual way to finite and infinite paths:
\[
\mathcal L:E^n\longrightarrow\mathcal A^*
\quad (n\geq1),
\qquad
\mathcal L:E^\infty\longrightarrow\mathcal A^\infty.
\]
For \(n\geq1\), let $\mathcal L^n=\mathcal L(E^n)$
be the set of labelled paths of length \(n\), and let
$
\mathcal L^\infty=\mathcal L(E^\infty)$
be the set of infinite labelled paths. We also regard \(\omega\) as a labelled
path of length \(0\), and set
\[
\mathcal L^{\geq1}=\bigcup_{n\geq1}\mathcal L^n,\qquad
\mathcal L^*=\mathcal L^{\geq1}\cup\{\omega\},\qquad
\mathcal L^{\leq\infty}=\mathcal L^*\cup\mathcal L^\infty.
\]

For \(\alpha\in\mathcal L^*\) and \(A\in\mathcal P(E^0)\), the relative range
of \(\alpha\) with respect to \(A\) is the set
\[
r(A,\alpha)=
\begin{cases}
\{r(\lambda)\mid \lambda\in E^*,\ \mathcal L(\lambda)=\alpha,\ s(\lambda)\in A\},
& \text{if } \alpha\in\mathcal L^{\geq1},\\[2mm]
A, & \text{if } \alpha=\omega.
\end{cases}
\]
The range of \(\alpha\), denoted by \(r(\alpha)\), is defined by $
r(\alpha)=r(E^0,\alpha).$
Thus \(r(\omega)=E^0\), and, if \(\alpha\in\mathcal L^{\geq1}\), then
\[
r(\alpha)=\{r(\lambda)\mid \lambda\in E^*,\ \mathcal L(\lambda)=\alpha\}.
\]
For \(A\subseteq E^0\), we also define
\[
\mathcal L(AE^1)
=
\{\mathcal L(e)\mid e\in E^1,\ s(e)\in A\}
=
\{a\in\mathcal A\mid r(A,a)\neq\emptyset\}.
\]

A labelled path \(\alpha\) is a beginning of a labelled path \(\beta\) if $\beta=\alpha\beta'$
for some labelled path \(\beta'\). Labelled paths \(\alpha\) and \(\beta\) are
called comparable if one is a beginning of the other. If
\(\alpha=\alpha_1\alpha_2\cdots\alpha_n\in\mathcal L^n\), then, for
\(1\leq i\leq j\leq n\), we define
$
\alpha_{i,j}=\alpha_i\alpha_{i+1}\cdots\alpha_j,
$
and we set \(\alpha_{i,j}=\omega\) whenever \(j<i\). Define \(\overline{\mathcal{L}^\infty} = \overline{\mathcal{L}(E^\infty)}=\{\alpha \in \mathcal{A}^\infty \mid \alpha_{1,n} \in \mathcal{L}^*, \forall\ n \in \mathbb{N}\}\), that is, it is the set of all infinite words such that all beginnings are finite labelled paths. In addition, we write \(\overline{\mathcal{L}^{\leq \infty}}=\mathcal{L}^* \cup \overline{\mathcal{L}^\infty}\).

\begin{definition}[{\cite[page 4]{BCGW:lpaolg}}]\label{def:labelledspace}
A labelled space is a triple \((E,\mathcal L,\mathcal B)\), where
\((E,\mathcal L)\) is a labelled graph and \(\mathcal B\) is a family of subsets
of \(E^0\) which is closed under finite intersections and finite unions,
contains \(r(\alpha)\) for every \(\alpha\in\mathcal L^{\geq1}\), and is closed
under relative ranges, that is,
$
r(A,\alpha)\in\mathcal B
\quad
\text{for all } A\in\mathcal B \text{ and all } \alpha\in\mathcal L^*.
$
The family \(\mathcal B\) is called an accommodating family for
\((E,\mathcal L)\).

A labelled space \((E,\mathcal L,\mathcal B)\) is weakly left-resolving if, for
all \(A,B\in\mathcal B\) and all \(\alpha\in\mathcal L^{\geq1}\), we have
\[
r(A\cap B,\alpha)=r(A,\alpha)\cap r(B,\alpha).
\]
A weakly left-resolving labelled space such that \(\mathcal B\) is closed under
relative complements will be called normal.
\end{definition}

For a labelled space \((E,\mathcal L,\mathcal B)\), a nonempty set
\(A\in\mathcal B\) is called regular if, for every nonempty
\(B\in\mathcal B\) with \(B\subseteq A\), we have
$0<|\mathcal L(BE^1)|<\infty.$
The set of all regular elements of \(\mathcal B\), together with the empty set,
is denoted by \(\mathcal B_{\mathrm{reg}}\). For \(\alpha\in\mathcal L^*\), define
\[
\mathcal B_\alpha
=
\mathcal B\cap\mathcal P(r(\alpha))
=
\{A\in\mathcal B\mid A\subseteq r(\alpha)\}.
\]
If the labelled space is normal, then \(\mathcal B_\alpha\) is a Boolean
algebra for each \(\alpha\in\mathcal L^{*}\).

In \cite{BCGW:lpaolg} Giuliano Boava et al. introduced the Leavitt path algebra of a labelled graph as the algebraic version of labelled graph \(C^*\)-algebras \cite{BatesPask:caolg}.

\begin{definition}[{\cite[Definition 3.1]{BCGW:lpaolg}}]\label{Def}
Let \((E,\mathcal L,\mathcal B)\) be a normal labelled space and let \(R\) be a unital commutative ring. The {\it Leavitt labelled path algebra} associated with
\((E,\mathcal L,\mathcal B)\) with coefficients in \(R\), denoted by
\(L_K(E,\mathcal L,\mathcal B)\), is the universal \(R\)-algebra with generators  $\{p_A\mid A\in\mathcal B\}$ and $\{s_a,s_a^*\mid a\in\mathcal A\},$
subject to the following relations:
\begin{enumerate}
\item
\(p_{A\cap B}=p_Ap_B\),
\(p_{A\cup B}=p_A+p_B-p_{A\cap B}\), and \(p_\emptyset=0\), for every
\(A,B\in\mathcal B\);

\item
\(p_As_a=s_ap_{r(A,a)}\) and
\(s_a^*p_A=p_{r(A,a)}s_a^*\), for every \(A\in\mathcal B\) and
\(a\in\mathcal A\);

\item
\(s_a^*s_a=p_{r(a)}\) and \(s_b^*s_a=0\) if \(b\neq a\), for every
\(a,b\in\mathcal A\);

\item
\(s_as_a^*s_a=s_a\) and \(s_a^*s_as_a^*=s_a^*\), for every
\(a\in\mathcal A\);

\item
$
p_A=\sum_{a\in\mathcal L(AE^1)}s_ap_{r(A,a)}s_a^*,
$
for every \(A\in\mathcal B_{\mathrm{reg}}\).
\end{enumerate}
\end{definition}



Following \cite{BdCM17, BCGW:lpaolg, dCvW20}, for a weakly left-resolving labelled space \((E, \mathcal{L}, \mathcal{B})\), consider the set
\begin{equation*}
    S=\{(\alpha, A, \beta) \mid \alpha, \beta \in \mathcal{L}^*, A\in \mathcal{B}_\alpha \cap \mathcal{B}_\beta, A\neq \emptyset\} \cup \{0\},
\end{equation*}
with binary operation as follows: \(s\cdot 0=0\cdot s=0\) for all \(s \in S\) and, if \(s=(\alpha, A, \beta)\) and \(t=(\gamma, B, \delta)\) are in $S$, then $s^*=(\beta, A, \alpha)$ and 
\[
s\cdot t =
\begin{cases}
	(\alpha\gamma',\, r(A, \gamma') \cap B,\, \delta) & \text{if } \gamma = \beta\gamma' \text{ and } r(A,\gamma') \cap B \neq \emptyset, \\
	(\alpha,\, A \cap r(B, \beta'),\, \delta\beta') & \text{if } \beta = \gamma\beta' \text{ and } A \cap r(B,\beta') \neq \emptyset, \\
	0 & \text{otherwise.}
\end{cases}
\]
The set $S$ endowed with the operations above is an inverse semigroup with zero element $0$ (\cite[Proposition 3.4]{BdCM17}).
The semilattice of idempotents of $S$ is denoted by
\begin{equation*}
    E(S)=\{(\alpha, A,\alpha) \mid \alpha \in \mathcal{L}^* \ \text{and} \ A\in \mathcal{B}_{\alpha}\} \cup \{0\}.
\end{equation*}

The natural order on the semilattice $E(S)$ is given by $p \le q$ if only if $pq = p$. In our case, the order can described by noticing that if $p = (\alpha, A, \alpha)$ and $q = (\beta, B, \beta)$, then
$p \le q$ if and only if $\alpha  = \beta\alpha'$ and $A\subseteq r(B, \alpha')$ (\cite[Proposition 4.1]{BdCM17}).

Filters in $E(S)$ are related to labeled paths in $(E, \mathcal{L})$ as follows. Let $\alpha \in \overline{\mathcal{L}^{\leq \infty}}$ and $\{\mathcal{F}_n\}_{0\le n \le |\alpha|}$ (understanding that $0\le n \le |\alpha|$ means $0\le n < \infty$ when $\alpha \in \overline{\mathcal{L}^{ \infty}}$) be a family such that $\mathcal{F}_n$ is a filter in $ \mathcal{B}_{\alpha_{1, n}}$ for every $n > 0$, and $\mathcal{F}_0$ is
either a filter in $\mathcal{B}$ or $\mathcal{F}_0 \neq \emptyset$. The family $\{\mathcal{F}_n\}_{0\le n \le |\alpha|}$ (understanding that $0\le n \le |\alpha|$ is a {\it complete family} for $\alpha$ if $$\mathcal{F}_n = \{A\in \mathcal{B}_{\alpha_{1, n}}\mid r(A, \alpha_{n+1}) \in \mathcal{F}_{n+1}\}$$
for all $n\ge 0$.

\begin{prop}[{\cite[Theorem 4.13]{BdCM17}}]
Let $(E, \mathcal{L}, \mathcal{B})$ be a normal labelled space. Then there is a bijective correspondence between filters in $E(S)$ and pairs $(\alpha, \{\mathcal{F}_n\}_{0\le n \le |\alpha|})$, where $\alpha \in \overline{\mathcal{L}^{\leq \infty}}$ and $\{\mathcal{F}_n\}_{0\le n \le |\alpha|}$ is a complete family for $\alpha$.
\end{prop}

Filters are of {\it finite type} if they are associated with pairs $(\alpha, \{\mathcal{F}_n\}_{0\le n \le |\alpha|})$ for which $|\alpha|< \infty$, and of {\it infinite type} otherwise.

A filter $\xi$ in $E(S)$ with associated labelled path $\alpha \in \overline{\mathcal{L}^{\leq \infty}}$  is sometimes denoted by $\xi^{\alpha}$
to stress the word $\alpha$; in addition, the filters in the complete family associated with $\xi^{\alpha}$ will be denoted by $\xi^{\alpha}_n$ (or simply $\xi_n$). Specifically,
$$\xi^{\alpha}_n = \{A\in \mathcal{B}\mid (\alpha_{1,n}, A, \alpha_{1,n})\in \xi^{\alpha}\}.$$

\begin{theorem}[{\cite[Theorems 5.10 and 6.7]{BdCM17}}]\label{thm:tight-fil}
Let $(E, \mathcal{L}, \mathcal{B})$ be a normal labelled space. Then the tight filters in $E(S)$ are:

$(1)$ The filters of infinite type for which the nonempty elements of their associated complete families are ultrafilters.

$(2)$ The filters of finite type $\xi^{\alpha}$ such that $\xi_{|\alpha|}$ is an ultrafilter in $\mathcal{B}_{\alpha}$ and for each $A\in \xi_{|\alpha|}$
at least one of the following conditions hold:   

(i) $\mathcal{L}(AE^1)$ is infinite;

$(ii)$ There exists $B\in \mathcal{B}_{\alpha}$ such that $\emptyset \neq B \subseteq A \cap E^0_{\textnormal{sink}}$.
\end{theorem}

Let $\textsf{T}$ denote the \emph{tight spectrum} of $E(S)$ in the sense of Exel \cite{EXEL}, whose elements are identified with tight filters in $E(S)$ (we refer the reader to \cite{BdCM17,dCvW20, EXEL} for the definition and full characterization of tight filters). Following \cite{BCGW:lpaolg}, we describe the topology on $\textsf{T}$ inherited from the product topology on $\{0,1\}^{E(S)}$, where $\{0,1\}$ has the discrete topology. For each $e \in E(S)$, define 
\begin{equation*}
    V_e=\{\xi \in \textsf{T} \mid e \in \xi\},
\end{equation*}
and for $\{e_1, \dots, e_n\}$ a finite (possibly empty) set in $E(S)$, we define
\begin{equation*}
    V_{e: e_1, \dots, e_n}=V_e\cap V_{e_1}^c \cap \dots \cap V_{e_n}^c=\{\xi \in T \mid e\in \xi, e_1 \notin \xi, \dots, e_n \notin \xi\}.
\end{equation*}
Sets of the form $ V_{e: e_1, \dots, e_n}$ form a basis of compact open sets for a Hausdorff topology on $\textsf{T}$ \cite[Remark 4.2]{BdCM20}.

Let $\mathbb{F}$ be the free group generated by $\mathcal{A}$ (identifying the identity of $\mathbb{F}$ with $\omega$). For every $t \in \mathbb{F}$, there exists a clopen set $V_t \subseteq \textsf{T}$, which is compact if $t\neq \omega$, and a homeomorphism $\varphi_t: V_{t^{-1}} \rightarrow V_t$ such that
\begin{equation*}
    \varphi=(\{V_t\}_{t\in \mathbb{F}}, \{\varphi_t\}_{t\in \mathbb{F}}) 
\end{equation*}
is a topological partial action of $\mathbb{F}$ on $\textsf{T}$ \cite[Proposition 3.12]{dCvW20}. In particular, $V_\omega=\textsf{T}$ and if $\alpha, \beta \in \mathcal{L}^*$, then $V_\alpha=V_{(\alpha, r(\alpha),\alpha)}$, $V_{\alpha^{-1}}=V_{(\omega, r(\alpha), \omega)}$, and $V_{(\alpha \beta^{-1})}=\varphi_{\beta^{-1}}^{-1}(V_{\alpha^{-1}})$, with $V_{(\alpha \beta^{-1})^{-1}} \neq \emptyset$ if and only if $r(\alpha) \cap r(\beta) \neq \emptyset$ \cite[Lemma 3.10]{dCvW20}. Moreover, if $V_t \neq \emptyset$, then $t=\alpha \beta^{-1}$ for some $\alpha, \beta \in \mathcal{L}^*$ \cite[Lemma 3.11(ii)]{dCvW20}, in this case 
$V_{\alpha \beta^{-1}}=V_{(\alpha, r(\alpha) \cap r(\beta), \alpha)}$ by \cite[Lemma 4.13]{dCGvW21}.

Let 
\begin{equation*}
    \mathbb{F} \ltimes_{\varphi} \textsf{T} =\{(\xi, t, \eta) \in \textsf{T}\times \mathbb{F} \times \textsf{T} \mid \xi \in V_{t^{-1}}, \text{ and } \xi = \phi_t(\eta)\} 
\end{equation*}
denote the transformation groupoid associated with the partial action $\varphi$, where the multiplication and inversion operations are defined by: 
\begin{center}
$(\xi, t, \eta)(\eta, s, \rho) = (\xi, ts, \rho)$ and $(\xi, t, \eta)^{-1} = (\eta, t^{-1}, \xi)$,  
\end{center}
respectively. Then $\mathbb{F} \ltimes_{\varphi} \textsf{T}$ is an ample Hausdorff groupoid \cite[Proposition 5.4]{dCvW20}, equipped  with the relative topology from the product topology on $\textsf{T}\times \mathbb{F} \times \textsf{T}$. Its unit space, $(\mathbb{F} \ltimes_{\varphi} \textsf{T})^{(0)}$, is identified with $\textsf{T}$. Moreover, as shown in the proof of \cite[Corollary 8.17]{BCGW:lpaolg}, every isotropy group of $\mathbb{F} \ltimes_{\varphi} \textsf{T}$ is either trivial or isomorphic to $\mathbb{Z}$. Furthermore, by \cite[Theorem 6.1]{BCGW:lpaolg}, \(L_K(E,\mathcal L,\mathcal B)\) is isomorphic to the Steinberg algebra $A_R( \mathbb{F} \ltimes_{\varphi} \textsf{T} )$ of the groupoid $ \mathbb{F} \ltimes_{\varphi}\textsf{T}$.

Combining these observations with Theorem \ref{thm:Lie-nil-TSA}, we provide a complete characterization of Lie nilpotency for Leavitt labelled path algebras.

\begin{theorem}\label{thm:nil-LLPA}
Let $R$ be a unital commutative algebra over a field $K$, let $(E, \mathcal{L}, \mathcal{B})$ be a normal labelled space, and let $\mathbb{F} \ltimes_{\varphi} \textsf{T}$ be its transformation groupoid.
Then the following statements are equivalent:

$(1)$ $L_R(E, \mathcal{L}, \mathcal{B})$ is Lie nilpotent;

$(2)$ Every orbit of $\mathbb{F} \ltimes_{\varphi} \textsf{T}$ consists of exactly one element;

$(3)$  $L_R(E, \mathcal{L}, \mathcal{B})$ is commutative;

$(4)$ For every $a \in \mathcal{A}$, the following conditions hold: \begin{enumerate} \item[\textup{(i)}] $r(A, a) = A \cap r(a)$ for all $A \in \mathcal{B}$; and \item[\textup{(ii)}] $r(a) \cap r(b) = \emptyset$ and $r(r(a), b) = \emptyset$ for all $b \in \mathcal{A} \setminus \{a\}$. \end{enumerate}
\end{theorem}
\begin{proof}
(1) $\Longleftrightarrow$ (2). It immediately follows from Theorem \ref{thm:Lie-nil-TSA}(2) and the note that every isotropy group of $\mathbb{F} \ltimes_{\varphi} \textsf{T}$ is either trivial or isomorphic to $\mathbb{Z}$.

(2) $\Longrightarrow$ (3). It follows from the note that $L_R(E, \mathcal{L}, \mathcal{B})\cong A_R(\mathbb{F} \ltimes_{\varphi} \textsf{T})$ and that
the group $R$-algebra of each isotropy group of $\mathbb{F} \ltimes_{\varphi} \textsf{T}$ is commutative.

(3) $\Longrightarrow$ (2). It immediately follows from Corollary \ref{cor:com-TSA} and the note that $L_R(E, \mathcal{L}, \mathcal{B})\cong A_R(\mathbb{F} \ltimes_{\varphi} \textsf{T})$.

(3) $\Longrightarrow$ (4). Assume that $L_R(E, \mathcal{L}, \mathcal{B})$ is commutative. For any $A\in\mathcal{B}$ and $a\in\mathcal{A}$, by the defining
relations, we have
\[
p_A s_a=s_a p_{r(A,a)}.
\]
Since $L_R(E,\mathcal{L},\mathcal{B})$ is commutative, it follows that
\[
s_a p_A=s_a p_{r(A,a)} \text{ and } p_{r(a)}p_A= s_{a}^*s_a p_A= s_{a}^*s_a p_{r(A,a)} = p_{r(A,a)},
\]
and so $p_{A\cap r(a)}=p_{r(A,a)}$. This implies that
\[
r(A,a)=A\cap r(a).
\]

Next, let $a,b\in\mathcal{A}$ with $a\neq b$.
By the defining relations, $s_a^*s_b=0$.
Since $L_R(E,\mathcal{L},\mathcal{B})$ is commutative, we also have
\[
s_a s_b^*=s_b^*s_a=0,
\] and so $$p_{r(a)\cap r(b)}=p_{r(a)}p_{r(b)} = s_{a}^*s_a s_{b}^*s_b = s_{a^*}(s_as_{b}^*)s_b =0.$$
It follows that
\[
r(a)\cap r(b)=\emptyset \text{ and } r(r(a),b)=r(a)\cap r(b) =\emptyset.
\]

(4) $\Longrightarrow$ (3). First, let $A\in\mathcal{B}$ and $a\in\mathcal{A}$.
We then have
\[p_A s_a=s_a p_{r(A,a)}=s_a p_{A\cap r(a)}.\]
On the other hand, 
\begin{center}
$s_ap_{r(a)} = s_a s^*_as_a = s_a$ and $s_ap_A = s_ap_{r(a)}p_A= s_ap_{A\cap s(a)}$,    
\end{center}
and so $p_As_a = s_a p_A$. Similarly, we also obtain that
\[p_A s_a^*=s_a^*p_A.\]

Let $a,b\in\mathcal{A}$ with $a\neq b$. We have $s_a^*s_b=0$, and 
$$s_bs_a^* = s_bp_{r(b)} p_{r(a)}s_a^* = s_b p_{r(b)\cap r(a)}s_a^*= s_b p_{
\emptyset}s^*_a=0,$$ and so $s^*_as_b = s_bs^*_a$.

Since $r(r(a), b) = \emptyset$, it follows that 
$$s_as_b = s_ap_{r(a)}s_b = s_as_bp_{r(r(a), b)} =0.$$ Similaly, we also have $s_bs_a=0$, and so $s_as_b = s_bs_a$. By a symmetric argument, we obtain that $$s^*_as^*_b = s^*_bs^*_a.$$

For every $a\in \mathcal{A}$, we have $s^*_a s_a = p_{r(a)}$. We next claim that $r(a)$ is regular. Indeed, let
$B\in\mathcal{B}$ be a nonempty set with $B\subseteq r(a)$.
By Item (i), we obtain that
\[
r(B,a)=B\cap r(a)=B,
\] and so $a\in\mathcal{L}(BE^1)$. 

On the other hand, if $b\in\mathcal{L}(BE^1)$ and $b\neq a$,
then
\[
\emptyset\neq r(B,b)
\subseteq r(r(a),b)=\emptyset,
\]
a contradiction. Therefore,
\[
\mathcal{L}(BE^1)=\{a\}.
\]
It follows that $r(a)$ is regular, showing the claim. 

Since $a\in\mathcal{L}(r(a)E^1)$ 
and $r(r(a),b)=\emptyset$ for every $b\neq a$, we obtain that
\[s^*_as_a=p_{r(a)}=\sum_{b\in\mathcal{L}(r(a)E^1)}
s_b p_{r(r(a),b)}s_b^*=s_a p_{r(r(a),a)}s_a^*=s_a p_{r(a)}s_a^*=s_as_a^*.
\]

From these observations, we immediately get that $L_R(E, \mathcal{L}, \mathcal{B})$ is commutative, thus finishing the proof.
\end{proof}

The following theorem provides a complete description of the structure of Lie solvable Leavitt labelled path algebras.

\begin{theorem}\label{thm:sol-LLPA}
Let $R$ be a unital commutative algebra over a field $K$, let $(E, \mathcal{L}, \mathcal{B})$ be a normal labelled space, and let $\mathbb{F} \ltimes_{\varphi} \textsf{T}$ be its transformation groupoid. Then the following statements hold:

$(1)$ For $\textnormal{char}(K)\neq 2$, $L_R(E, \mathcal{L}, \mathcal{B})$ is Lie solvable if and only if, for every $a \in \mathcal{A}$, the following conditions are satisfied: \begin{enumerate} \item[\textup{(i)}] $r(A, a) = A \cap r(a)$ for all $A \in \mathcal{B}$; and \item[\textup{(ii)}] $r(a) \cap r(b) = \emptyset$ and $r(r(a), b) = \emptyset$ for all $b \in \mathcal{A} \setminus \{a\}$. \end{enumerate}

$(2)$ For $\textnormal{char}(K) = 2$, $L_R(E, \mathcal{L}, \mathcal{B})$ is Lie solvable if and only if  every orbit of $\mathbb{F} \ltimes_{\varphi} \textsf{T}$ contains at most two elements, if and only if
$L_R(E, \mathcal{L}, \mathcal{B})$ is a subdirect product of a family of $R$-algebras $(M_{n_{\xi}}(R_{\xi}))_{\xi \in \textsf{T}}$, where $n_{\xi} \in \{1, 2\}$ and $R_{\xi} \in \{R, R[x, x^{-1}]\}$ for all $\xi \in \textsf{T}$. Moreover, in this case, if  $L_R(E, \mathcal{L}, \mathcal{B})$ is not commutative, then its derived length is exactly $3$.
\end{theorem}
\begin{proof}
(1) Notice that $L_R(E, \mathcal{L}, \mathcal{B})\cong A_R(\mathbb{F} \ltimes_{\varphi} \textsf{T})$, and every isotropy group of $\mathbb{F} \ltimes_{\varphi} \textsf{T}$ is abelian. By Theorem \ref{thm:Lie-sol-TSA1}(2), $L_R(E, \mathcal{L}, \mathcal{B})$ is Lie solvable if and only if every orbit of $\mathbb{F} \ltimes_{\varphi} \textsf{T}$ consists of exactly one element. By the equivalence of conditions (2) and (4) in Thereom \ref{thm:nil-LLPA}, we immediately get the statement.

(2) By Theorem \ref{thm:Lie-sol-TSA2} and Remark \ref{rem3.9}, 
$L_R(E, \mathcal{L}, \mathcal{B})$ is Lie solvable if and only if every orbit of $\mathbb{F} \ltimes_{\varphi} \textsf{T}$ contains at most two elements, if and only if $L_R(E, \mathcal{L}, \mathcal{B})$ is a subdirect product of a family of $R$-algebras 
$(M_{|\mathcal{O}(\xi)|}(R[(\mathbb{F} \ltimes_{\varphi} \textsf{T})^{\xi}_{\xi}])_{\xi \in  \textsf{T}}$. Moreover, it is known that each $(\mathbb{F} \ltimes_{\varphi} \textsf{T})^{\xi}_{\xi}$ is either trivial or isomorphic to $\mathbb{Z}$, and so each $R[(\mathbb{F} \ltimes_{\varphi} \textsf{T})^{\xi}_{\xi}]$ is isomorphic to either $R$ or $R[x, x^{-1}]$.
Therefore, $L_R(E, \mathcal{L}, \mathcal{B})$ is a subdirect product of a family of $R$-algebras $(M_{n_{\xi}}(R_{\xi}))_{\xi \in \textsf{T}}$, where $n_{\xi} \in \{1, 2\}$ and $R_{\xi} \in \{R, R[x, x^{-1}]\}$ for all $\xi \in \textsf{T}$, thus finishing the proof.
\end{proof}

We note that complete characterizations of Lie nilpotency and Lie solvability for Leavitt path algebras and ultragraph Leavitt path algebras were obtained by Nam and Zhang \cite{Nam-Zhang} and by Dinoy, Vilela, and Nam \cite{Romar-Vilela-Nam}, respectively. However, the class of Lie solvable Leavitt labelled path algebras properly contains the classes of Lie solvable Leavitt path algebras associated with graphs and ultragraphs. This is shown in the following example. 

\begin{example}{\label{infinite-clock}}
Let $K$ be a field and $C=(C^0, C^1, r,s)$ the graph with $C^0=\{v, w_n \mid n \in \mathbb{N} \}$, $C^1 = \{e_n \mid n \in \mathbb{N} \}$ and $r(e_n)=w_n$, $s(e_n)=v$ for all $n$ (see \cite[Example 1.6.12]{abrams-ara-molina}). Then, by \cite[Example 2.11]{abrans-dokuchaev-nam}, the corner algebra $vL_K(C)v$ is a commutative unital $K$-algebra that is not isomorphic to the Leavitt path algebra of any graph. Moreover, since every commutative ultragraph Leavitt path algebra is, in fact, a commutative Leavitt path algebra (see, e.g., \cite[Theorem 4.3(ii)]{Romar-Vilela-Nam}), it follows that $vL_K(C)v$ is not isomorphic to the Leavitt path algebra of any ultragraph. However, by \cite[Example 7.8]{BCGW:lpaolg}, the algebra  $vL_K(C)v$ can be realized as a Leavitt labelled path algebra. Thus, $vL_K(C)v$ is a Lie nilpotent and Lie solvable Leavitt labelled path algebra  that does not belong to the class of ultragraph Leavitt path algebras.
\end{example}

\section*{Acknowledgments}  
L. O. Clark would like to express her sincere gratitude to the International Centre of Research and Postgraduate Training in Mathematics (ICRTM), and her host, T. G. Nam, for the warm hospitality during her visit there. N. D. Nam and T. G. Nam were supported by the Vietnam National Foundation for Science and Technology Development (NAFOSTED) under grant NAFOSTED-TT-NCB-DL-2026-003. R.B. Muit was supported by European Mathematical Society-Committee for Developing Countries under EMS-CDC funding ID 1016.

\bibliographystyle{amsplain}
\bibliography{references}

\end{document}